\documentclass[hidelinks,onefignum,onetabnum,final]{siamart251216}

\usepackage{lipsum}
\usepackage{amsfonts}
\usepackage{graphicx}
\usepackage{epstopdf}
\usepackage{algorithmic}
\ifpdf
  \DeclareGraphicsExtensions{.eps,.pdf,.png,.jpg}
\else
  \DeclareGraphicsExtensions{.eps}
\fi

\newsiamremark{remark}{Remark}
\newsiamremark{hypothesis}{Hypothesis}
\crefname{hypothesis}{Hypothesis}{Hypotheses}
\newsiamthm{claim}{Claim}
\newsiamremark{fact}{Fact}
\crefname{fact}{Fact}{Facts}

\headers{Pseudo-energy law preserving methods for GM system}{Min Wang, and Xiaoli Li}

\title{Bound-Preserving and Pseudo-Energy-Law-Preserving Schemes for the Gierer--Meinhardt System: Analysis and Multiscale Dynamics\thanks{Submitted to the editors DATE.
\funding{This work is supported by 
the Fundamental Research Funds for the Central Universities (Nos. 800015B514 and 800015B458) and National Natural Science Foundation of China (Grant Nos. 12271302, 12131014).}}}

\author{Min Wang\thanks{Department of Computational Mathematics and Statistics, School of Science, China University of Mining and Technology, Beijing 10083, P.R. China.(\email{minwang@cumtb.edu.cn}.)}
\and Xiaoli Li\thanks{Corresponding author. School of Mathematics and State Key Laboratory of Cryptography and Digital Economy Security, Shandong University, Jinan, Shandong, 250100, P.R. China. 
  (\email{xiaolimath@sdu.edu.cn}.)}}

\usepackage{amsopn}

\ifpdf
\hypersetup{
  pdftitle={A class of efficient and pseudo-energy law preserving method for the Gierer-Meinhardt system},
  pdfauthor={*** and ***}
}
\fi

\usepackage{graphicx, color, epstopdf}
\usepackage{epsfig,amssymb,amsmath,version,mathtools}
\usepackage{amssymb,version,graphicx,fancybox,mathrsfs,graphics}
\usepackage[notcite,notref]{showkeys}
\usepackage{cases}
\usepackage{subfigure}
\usepackage{color}
\usepackage{stmaryrd}
\usepackage{multirow}
\usepackage{booktabs,siunitx}
\usepackage{booktabs}
\usepackage{multicol}
\usepackage[inline]{enumitem}

\newtheorem{thm}{\bf Theorem}[section]

\newtheorem{lmm}{\bf Lemma}[section]
\newtheorem{assumption}{\bf Assumption}[section]

\theoremstyle{definition}

\newtheorem{exm}{\bf Example} 
\newenvironment{example}{\begin{exm}} {\end{exm}} 

\newcommand{\bs}[1]{\boldsymbol{#1}}
\graphicspath{{figure/}}

\graphicspath{{./Figures/} }

\begin{document}
 \bibliographystyle{plain}
\maketitle
%
%
%
\begin{abstract}
We develop linear structure-preserving schemes for the Gierer--Meinhardt system, with particular emphasis on bound preservation, pseudo-energy preservation, and multiscale dynamics. Under the parameter relations $p+1=r$ and $q+1=s$, we derive that the system possesses a skew-gradient structure and an associated pseudo-energy law. By combining new Lagrange multiplier approach with spectral Galerkin spatial discretization, we construct first- and second-order schemes that preserve the prescribed lower bounds for concentrations of the activator and inhibitor and satisfy either a modified or the original discrete pseudo-energy law. The resulting algorithms require only linear elliptic solves, nodal projections, and a scalar correction at each time step, thereby avoiding nonlinear coupled systems. For the second-order scheme that preserves the original discrete pseudo-energy law, we derive a conditional finite-time error estimate with second-order accuracy in time and spectral accuracy in space. We further establish local existence and uniqueness of the scalar correction and provide a constructive bracketing interval under a transversality condition. Numerical experiments verify the theoretical convergence rates and demonstrate the ability of the proposed schemes to robustly resolve several characteristic multiscale phenomena, including $\varepsilon$-dependent spatial localization, $\tau$-dependent fast initial-layer relaxation and quasi-steady limit as $\tau\to0$, pulse splitting and long-time pattern evolution.
\end{abstract}
\section{Introduction}
The Turing reaction--diffusion framework is one of the classical
mechanisms for explaining self-organized pattern formation in
developing biological systems
\cite{lengyel1992chemical,kondo2010reaction,doi:10.1126/science.1200815,
marciniak2017instability,xiang2022turing,villar2023general}.
Among such models, the rational Gierer--Meinhardt (GM) system
\cite{gierer1972theory} has attracted considerable attention in
biological morphogenesis, see also the classical monograph of Murray
\cite{Murray2007MathematicalBiologyI}. Its basic mechanism is
short-range activation coupled with long-range inhibition: the
activator promotes its own production and that of the inhibitor,
whereas the inhibitor suppresses the activator and typically diffuses
more rapidly. This interaction can destabilize a homogeneous state and
generate periodic or localized spatial patterns. The GM system has been widely used to describe localization and pattern
formation in applications such as cell differentiation and
morphogenesis \cite{holloway1995order}, biological pattern formation
\cite{meinhardt1982models}, and seashell pattern development
\cite{meinhardt2009algorithmic}. In this work, we consider the following
two-component GM system with homogeneous Neumann boundary conditions:
\enlargethispage{3\baselineskip}
\begin{equation}\label{General Neumann GM system}
\begin{dcases}
\frac{\partial U}{\partial t}=D_1 \Delta U+f(U,V),\ \  & x\in \Omega,\;\; t>0,\\
\tau \frac{\partial V}{\partial t}=D_2 \Delta V+g(U,V),\ \ & x\in\Omega,\;\; t>0,\\
\frac{\partial U}{\partial n}= \frac{\partial V}{\partial n}=0, & x\in {\partial \Omega},\;\; t\ge 0,\\
U(x,0)=U_0(x),\quad  V(x,0)=V_0(x),\quad   & x\in {\bar \Omega},\\
\end{dcases}
\end{equation}
where the nonlinear terms are given by
\begin{equation}\label{fguv}
f(U,V)= \frac{U^p}{V^q}- U+\alpha_2,\quad  g(U,V)=\frac{U^r}{V^s}- V.
\end{equation}
Here, $\Omega \subset \mathbb R^d$ ($d = 1,2$) is a bounded domain with Lipschitz boundary $\partial\Omega$, and $U(x,t)\geq 0$, $V(x,t)>0$ denote the concentrations of the activator and inhibitor, respectively. The parameter $\tau$ is positive and $\alpha_2$ is nonnegative, while $p$, $q$, and $r$, $s$ are positive real numbers. The diffusion coefficients $D_1$, $D_2$ are nonnegative. With $D_1=\varepsilon^2$ and $\varepsilon\ll1$, distinct scalings of $D_2$ lead to different spike dynamics, including stable multi-spike states and Hopf oscillations for $D_2=\mathcal{O}(1)$, and spike self-replication for $D_2=\mathcal{O}(\varepsilon^2)$.

Analytical and numerical investigations of localized patterns in the GM model, have garnered significant interest due to their complex dynamical behaviors. Depending on the parameter regimes, the GM system exhibits phenomena such as pulse-splitting (or self-replication) \cite{kolokolnikov2005pulse, doelman2007nonlinear} and oscillatory instabilities arising from Hopf bifurcations \cite{gomez2021hopf}. Extensive theoretical research has focused on the existence and stability of spiky steady states, both on bounded intervals and in unbounded domains \cite{iron2001stability, doelman2001spatially, doelman2001large, 2007Existence}, with a comprehensive overview provided in \cite{Wei2014}.
Moreover, Sun et al. \cite{sun2005slow} investigated dynamical instabilities, including competition and oscillatory phenomena, in spike-type solutions.
In general, deriving an analytical solution to this problem can be quite challenging. Numerical methods, therefore, serve as a highly effective approach for its resolution. Sun et al. \cite{sun2003numerical} employed asymptotic analysis and moving mesh techniques to accurately capture spike dynamics in singularly perturbed regimes. Qiao \cite{qiao2008numerical} implemented a moving mesh finite element method to track spike evolution in 2D systems characterized by parameters $p=r=2,\ q=1$, considering both the cases $\tau=0$ and $\tau>0$. Additional approaches include spectral collocation methods \cite{mccourt2008spectral} and Alternating Direction Implicit orthogonal spline collocation methods \cite{fernandes2012adi}, primarily applied to the classical case where $p=r=2,\ q=1$.

To the best of our knowledge, existing numerical studies of the Gierer--Meinhardt (GM) system have focused predominantly on nonlinear schemes, while comparatively little attention has been devoted to linear methods that rigorously preserve the nonnegativity of the density or
concentration variables $U$ and $V$. The strong nonlinear coupling in the GM system makes it particularly challenging to achieve linearity, bound preservation, and structural stability simultaneously. A variety of positivity- or bound-preserving strategies have been
developed for nonlinear partial differential equations. These include cut-off techniques \cite{LU201324,10113720M1333456}, which are simple
to implement but may destroy other discrete structures such as mass conservation; discrete maximum-principle-preserving schemes \cite{du2021maximum,li2018high,li2020monotonicity}, which may require additional restrictions on the discretization; post-processing techniques \cite{zhang2011maximum,zhang2010positivity}, which have been developed primarily for hyperbolic conservation laws; convex-splitting approaches \cite{chen2019positivity,liu2018positivity,hu2020fully},
which typically lead to nonlinear algebraic systems; and reformulation strategies \cite{huang2021bound}, which enforce positivity through a transformation of the original variables. Despite these developments,
linear, robust, and structure-preserving bound-preserving methods for the GM system remain relatively limited.

Hence, in this work, we develop a class of linear bound-preserving schemes that are compatible with the pseudo-energy structure of the GM system and investigate their performance in resolving the associated multiscale dynamics. The main contributions of this work are summarized as follows:
\begin{itemize}
    \item
    Under the structural conditions
 $   
        p+1=r,\ 
        q+1=s,
$
    we recast the GM system into a skew-gradient formulation and derive
    the corresponding pseudo-energy law. Based on this structure, we
    combine a new Lagrange-multiplier formulation with a spectral Galerkin
    discretization to construct first- and second-order
    bound-preserving schemes. Depending on the treatment of the scalar
    correction, the resulting schemes preserve either a modified or the
    original discrete pseudo-energy law.

    \item
    For the second-order scheme preserving the original discrete
    pseudo-energy law, we establish a conditional finite-time error
    estimate with second-order accuracy in time and spectral accuracy in
    space. We also prove the local existence and uniqueness of the
    associated scalar correction and construct a valid bracketing
    interval under an appropriate transversality condition, thereby
    providing a rigorous foundation for its numerical realization.

    \item
    In particular, the small parameters $\varepsilon$ and $\tau$ generate
distinct spatial and temporal scales, respectively, leading to sharply
localized patterns and fast--slow dynamics that pose additional
challenges for numerical approximation. Numerical experiments confirm the predicted convergence rates and
    demonstrate the robustness of the proposed schemes in resolving
    several characteristic multiscale behaviors of the GM system,
    including $\varepsilon$-dependent spatial localization,
    $\tau$-dependent fast initial-layer relaxation and quasi-steady limit as $\tau\to0$, pulse-splitting phenomena and long-time pattern evolution.
\end{itemize}

The remainder of the paper presents the numerical schemes in Section 2, their structure, implementation, and error analysis in Section 3, numerical results in Section 4, and concluding remarks in Section 5.

\section{Model reformulation and structure-preserving schemes}

Under $p+1=r$ and $q+1=s$, the GM system admits a skew-gradient
formulation \cite{yanagida2002mini}, which provides the structural basis
for the schemes developed below. Define
\begin{equation}\label{nonlinear_potential-H}
H(U,V)
=
-\frac r2U^2+\frac q2V^2+\frac{U^r}{V^q}+r\alpha_2U.
\end{equation}

We next demonstrate that the aforementioned system \eqref{General Neumann GM system}
 can be reformulated as a skew-gradient structure and establish its associated pseudo-energy law.
\begin{thm}
Assuming $p+1=r,\ q+1=s$, the GM system \eqref{General Neumann GM system} can be reformulated into skew-gradient structure
\begin{equation}\label{skew-gradient-GM}
\begin{dcases}
rU_t=-\frac{\delta}{\delta U}E[U,V]:=-\mu=rD_1 \Delta U+r f(U,V),\\
q\tau V_t=\frac{\delta}{\delta V}E[U,V]:=-\nu=qD_2 \Delta V+q g(U,V),
\end{dcases}
\end{equation}
where $\frac{\delta}{\delta F}$ denotes the variational derivative to $F$ and the energy functional $$E[U,V]=\int_\Omega\frac12rD_1|\nabla U|^2-\frac12 qD_2|\nabla V|^2-H(U,V)\mathrm{d}x,$$ with nonlinear potential $H(U,V)$ defined as \eqref{nonlinear_potential-H}. Hence the pseudo-energy law satisfied by the GM model can be described as follows
$$\frac{\mathrm{d}E}{\mathrm{d}t}=-\frac1r\|\mu\|^2+\frac{1}{q\tau}\|\nu\|^2.$$
\end{thm}
\begin{proof}
Under $p+1=r$ and $q+1=s$,
$$H_U(U,V)=rf(U,V),
\qquad
H_V(U,V)=-qg(U,V).$$
Hence, using the homogeneous Neumann boundary conditions,
$$\frac{\delta E}{\delta U}
=-rD_1\Delta U-rf(U,V)=-rU_t,\quad\frac{\delta E}{\delta V}=qD_2\Delta V+qg(U,V)=q\tau V_t.$$
Thus$$\mu=\frac{\delta E}{\delta U}=-rU_t,
\qquad
\nu=-\frac{\delta E}{\delta V}=-q\tau V_t,$$
and therefore
$$\frac{dE}{dt}=-\frac1r\|\mu\|^2+\frac1{q\tau}\|\nu\|^2.$$
\end{proof}


\subsection{Spatial discretization}

Let $\Omega=(-1,1)^d$ and $\mathbb P_N$ denote the polynomials of
degree at most $N$. Let $\{x_i\}_{i=0}^N$ be the LGL points and define
\begin{align*}
\bar\Sigma_N=\{(x_{i_1},\ldots,x_{i_d}):0\le i_k\le N\},\qquad\Sigma_N=\{(x_{i_1},\ldots,x_{i_d}):1\le i_k\le N-1\}.
\end{align*}
Let $a>0$ denote the prescribed lower bound for $V$. We use the Neumann-compatible tensor-product
spectral space
\begin{align}
{\bs V}_{\!N}
=
\operatorname{span}
\left\{
\prod_{k=1}^d\phi_{i_k}(x_k):
0\le i_k\le N-2
\right\},
\end{align}
where
$$\phi_i(x)
=
L_i(x)
-\frac{i(i+1)}{(i+2)(i+3)}L_{i+2}(x),
\qquad
0\le i\le N-2,$$
which satisfies the homogeneous Neumann condition
\cite{cheng2022new}. Introducing nodal Lagrange multipliers
$\lambda_{U,N}$ and $\lambda_{V,N}$, the semi-discrete system reads 
\begin{equation}\label{varia-formul}
\begin{dcases}
\langle \partial_tU_N,\phi\rangle_N+D_1\langle \nabla U_N,\nabla\phi\rangle_N=\langle \lambda_{U,N}+f(U_N,V_N),\phi\rangle_N, & \phi\in \bs V_N,\\
\tau\langle\partial_t V_N,\psi\rangle_N+D_2 \langle \nabla V_N,\nabla\psi\rangle_N=\langle \lambda_{V,N}+g(U_N,V_N),\psi\rangle_N, & \psi\in \bs V_N,
\end{dcases}
\end{equation}
and
\begin{equation}
\begin{dcases}
\lambda_{U,N} \geq 0, \quad  U_N(z, t)  \geq 0, \quad \lambda_{U,N} U_N =0, \\
\lambda_{V,N} \geq 0, \quad V_N(z, t)  \geq a, \quad \lambda_{V,N} (V_N-a) =0, \\
U_N(x, 0)=U_N^0(x), V_N(x, 0)=V_N^0(x).
\end{dcases}
\end{equation}
where $\langle\cdot,\cdot\rangle_N$ is the discrete inner product associated with the Legendre-Gauss-Lobatto quadrature.

\subsection{Temporal discretization}

Motivated by the Lagrange-multiplier framework
\cite{van2019positivity,cheng2022new} and the scalar auxiliary variable approach, in this work, to construct a linear scheme satisfying a modified discrete pseudo-energy law, we introduce an auxiliary scalar $\xi(t)\equiv1$ and augment the
continuous energy identity by
\begin{equation}\label{auxiliary-energy-law}
\frac{d}{dt}\bigl(E+\xi\bigr)
=
-\frac1r\|\mu\|^2
+\frac1{q\tau}\|\nu\|^2.
\end{equation}
\subsubsection{The first-order and second-order schemes with modified energy law}
The first order scheme based on the backward Euler method can be written as follows:\\
{\bf{Scheme I: First-order scheme.}}\\
{\bf{Step 1:}} Solve $(\widetilde{U}^{n+1} ,\widetilde{V}^{n+1} )$ and $(\mu ^{n+1},\nu ^{n+1})$ from
\begin{align*}
\begin{dcases}
r\frac{\widetilde{U}^{n+1}-U^n}{\Delta t}=-\mu^{n+1},\\
\mu ^{n+1}=-rD_1 \Delta \widetilde{U} ^{n+1}-r\xi^nf(U ^n,V ^n)+S_U(\widetilde{U} ^{n+1}-U ^n),
\end{dcases}
\end{align*}
and
\begin{align*}
\begin{dcases}
 q\tau\frac{\widetilde{V} ^{n+1}-V ^n}{\Delta t}=-\nu ^{n+1},\\
 \nu ^{n+1}=-qD_2 \Delta \widetilde{V} ^{n+1}-q\xi^ng(U ^n,V ^n)+S_V(\widetilde{V} ^{n+1}-V ^n).
\end{dcases}
\end{align*}
{\bf{Step 2:}} Let $\lambda^0 \equiv 0$ and set
$h(v)=v-a$. Solve $({U}^{n+1},\lambda^{n+1}_{U,h})$ and $({V}^{n+1},\lambda^{n+1}_{V,h})$ from
\begin{align}\label{SAV-GM-systems-Lagran-3}
\begin{dcases}
r\frac{{U} ^{n+1}-\widetilde{U} ^{n+1}}{\Delta t}=\lambda^{n+1}_{U,h},&\lambda^{n+1}_{U,h}\geq0,\ U ^{n+1}\geq0,\ \lambda^{n+1}_{U,h}U ^{n+1}=0,\\
q\tau \frac{{V} ^{n+1}-\widetilde{V} ^{n+1}}{\Delta t}=\lambda^{n+1}_{V,h}h^\prime(V^{n+1}),&\lambda^{n+1}_{V,h}\geq0,\ h(V^{n+1})\geq0,\ \lambda^{n+1}_{V,h}h(V^{n+1})=0.
\end{dcases}
\end{align}
{\bf{Step 3:}} Plug $(U ^{n+1},V ^{n+1})$ and $(\mu ^{n+1},\nu ^{n+1})$ into following equation to solve $\xi ^{n+1}$
\begin{align}\label{SAV-GM-systems-Lagran-5}
\frac{E^{n+1}-E^n}{\Delta t}+\frac{\xi ^{n+1}-\xi ^n}{\Delta t}=-\frac1r\|\mu ^{n+1}\|^2+\frac{1}{q\tau}\|\nu ^{n+1}\|^2,
\end{align}
with $E^n=E[U^n,V^n]$.


From \eqref{SAV-GM-systems-Lagran-5}, we can obtain the modified discrete energy satisfying  $$ (E^{n+1}+\xi ^{n+1}-1)-(E^{n}+\xi ^{n}-1)=\Delta t(-\frac1r\|\mu ^{n+1}\|^2+\frac{1}{q\tau}\|\nu ^{n+1}\|^2).$$
Next we give a semi-implicit scheme based on the Crank-Nicolson formula.\\
{\bf{Scheme II: Second-order scheme.}}\\
{\bf{Step 1:}} Solve $(\widetilde{U}^{n+1} ,\widetilde{V}^{n+1} )$ and $(\mu ^{n+\frac12},\nu ^{n+\frac12})$ from
\begin{equation*}
\begin{dcases}
r\frac{\widetilde{U} ^{n+1}-U ^n}{\Delta t}=-\mu ^{n+\frac12},\\
\mu ^{n+\frac12}=-rD_1 \Delta \frac{\widetilde{U} ^{n+1}+U ^n}{2}-r\widehat{\xi}^{n+\frac12}f(\widehat{U} ^{n+\frac12},\widehat{V} ^{n+\frac12})+S_U\frac{\widetilde{U} ^{n+1}+U ^n}{2}-S_U\widehat{U} ^{n+\frac12},
\end{dcases}
\end{equation*}
and
\begin{equation*}
\begin{dcases}
q\tau\frac{\widetilde{V} ^{n+1}-V ^n}{\Delta t}=-\nu ^{n+\frac12},\\
\nu ^{n+\frac12}=-qD_2 \Delta \frac{\widetilde{V} ^{n+1}+V ^n}{2}-q\widehat{\xi}^{n+\frac12}g(\widehat{U} ^{n+\frac12},\widehat{V} ^{n+\frac12})+S_V\frac{\widetilde{V} ^{n+1}+V ^n}{2}-S_V\widehat{V} ^{n+\frac12},
\end{dcases}
\end{equation*}
where $\widehat{U} ^{n+\frac12},\ \widehat{V} ^{n+\frac12},\ \widehat{\xi} ^{n+\frac12}$ are any explicit $\mathcal{O}(\Delta t^2)$ approximations. Here we choose
$$\widehat{U} ^{n+\frac12}=\frac32U^n -\frac12U^{n-1} ,\ \
\widehat{V} ^{n+\frac12}=\frac32V^n -\frac12V^{n-1} ,\ \ \widehat{\xi} ^{n+\frac12}=\frac32\xi^n -\frac12\xi^{n-1} .$$
{\bf{Step 2:}}  Let $\lambda ^0\equiv0$ and solve $(U^{n+1},\ \lambda^{n+1}_{U,h})$,\ $(V^{n+1},\ \lambda^{n+1}_{V,h})$ from \eqref{SAV-GM-systems-Lagran-3}.\\
{\bf{Step 3:}} Plug $(U^{n+1},V^{n+1})$ and $(\mu ^{n+\frac12},\nu ^{n+\frac12})$ into following equation to solve $\xi ^{n+1}$.
\begin{equation*}
\frac{E^{n+1}-E^n}{\Delta t}+\frac{\xi ^{n+1}-\xi ^n}{\Delta t}=-\frac1r\|\mu ^{n+\frac12}\|^2+\frac{1}{q\tau}\|\nu ^{n+\frac12}\|^2.
\end{equation*}
Next, we will give the unique solvability of the proposed schemes.
\begin{thm}\label{thm:solvability-schemes-I-II}
For given data from the preceding time levels, Schemes~I and II admit unique fully discrete solutions
$U_N^{n+1},V_N^{n+1}\in{\bs V}_{\!N}$ and a unique scalar $\xi^{n+1}$.
\end{thm}
\begin{proof}
We present the proof for Scheme~I, the argument for Scheme~II follows analogously.
At the predictor step, the coefficient matrices have the
tensor-product form
\begin{align*}
A_U
&=
\left(\frac1{\Delta t}+\frac{S_U}{r}\right)
(M\otimes M^\top)
+
D_1\bigl(S\otimes M^\top+M\otimes S^\top\bigr),\\
A_V
&=
\left(\frac{\tau}{\Delta t}+\frac{S_V}{q}\right)
(M\otimes M^\top)
+
D_2\bigl(S\otimes M^\top+M\otimes S^\top\bigr),
\end{align*}
where $M$ and $S$ are the spectral mass and stiffness matrices.
Since $M$ is positive definite, $S$ is positive semidefinite, and
$\Delta t,\tau>0$, both $A_U$ and $A_V$ are positive definite.
Hence the predictor
$(\widetilde U_N^{n+1},\widetilde V_N^{n+1})$ is uniquely determined.

The KKT conditions in Step~2 are solved uniquely by the corresponding
nodal projections onto the prescribed admissible intervals.
Finally, the scalar equation in Step~3 is linear in $\xi^{n+1}$ and
therefore determines $\xi^{n+1}$ uniquely. The same argument applies
to Scheme~II.
\end{proof}
\subsubsection{First-order and second-order schemes with original energy law}

In this subsection, we further modify the preceding schemes so that the original discrete energy
law is preserved. We give below the first- and second-order schemes.\\
{\bf{Scheme III: First-order scheme.}}\\ 
{\bf{Step 1.}} Solve $(\widetilde{U}^{n+1} ,\widetilde{V}^{n+1} )$ and $(\mu^{n+1},\nu^{n+1})$ from
\begin{align*}
\begin{dcases}
\frac{\widetilde{U} ^{n+1}-U ^n}{\Delta t}=\frac{-\mu^{n+1}}{r},\\
\mu^{n+1}=-r D_1 \Delta \widetilde{U} ^{n+1}-rf(U ^n,V ^n)+(S_U\widetilde{U} ^{n+1}-S_UU ^n),
\end{dcases}
\end{align*}
and
\begin{align*}
\begin{dcases}
 \tau\frac{\widetilde{V} ^{n+1}-V ^n}{\Delta t}=\frac{-\nu^{n+1}}{q},\\
 \nu^{n+1}= -qD_2 \Delta \widetilde{V} ^{n+1}-qg(U ^n,V ^n)+(S_V\widetilde{V} ^{n+1}-S_VV ^n),
\end{dcases}
\end{align*}
We introduce another Lagrange multiplier $\xi^{n+1}$ in the second step to enforce the original discrete pseudo-energy law.

{\bf{Step 2.}} Solve $\left(U^{n+1},V^{n+1},\xi^{n+1}, \lambda_U^{n+1},\lambda_V^{n+1}\right)$ from
\begin{align}\label{SAV-GM-systems-Lagran-ori-2}
 \begin{dcases}
\frac{\left(U^{n+1}(\boldsymbol{z})-\widetilde{U}^{n+1}(\boldsymbol{z})\right)}{\Delta t}=\lambda_{U}^{n+1}(\boldsymbol{z}) +\xi^{n+1}, &\forall \boldsymbol{z} \in \Sigma_N,\\
\frac{\tau\left(V^{n+1}(\boldsymbol{z})-\widetilde{V}^{n+1}(\boldsymbol{z})\right)}{\Delta t}=\lambda_{V}^{n+1}(\boldsymbol{z}) h^{\prime}\left(V^{n+1}(\boldsymbol{z})\right)+\xi^{n+1}, &\forall \boldsymbol{z} \in \Sigma_N,\\
 \lambda_{U}^{n+1}(\boldsymbol{z}) \geq 0, U^{n+1}(\boldsymbol{z}) \geq 0, \lambda_{U}^{n+1}(\boldsymbol{z}) U^{n+1}(\boldsymbol{z})=0, & \forall \boldsymbol{z} \in \Sigma_N, \\
 \lambda_{V}^{n+1}(\boldsymbol{z}) \geq 0, h\left(V^{n+1}(\boldsymbol{z})\right) \geq 0, \lambda_{V}^{n+1}(\boldsymbol{z}) h\left(V^{n+1}(\boldsymbol{z})\right)=0, &\forall \boldsymbol{z} \in \Sigma_N, \\
 \frac{E^{n+1}-E^n}{\Delta t}=-\frac1r\|\mu ^{n+1}\|^2+\frac{1}{q\tau}\|\nu ^{n+1}\|^2.
\end{dcases}
\end{align}
{\bf{Scheme IV: Second-order scheme.}}\\
{\bf{Step 1.}} Solve $(\widetilde{U}^{n+1} ,\widetilde{V}^{n+1} )$ and $(\mu^{n+\frac{1}{2}},\nu^{n+\frac{1}{2}})$ from
\begin{align}\label{2nd-SAV-GM-systems-Lagran-ori-1}
\begin{dcases}
\frac{\widetilde{U}^{n+1}-U^n}{\Delta t}=\frac{-\mu^{n+\frac{1}{2}}}{r},\\
\mu^{n+\frac{1}{2}}=  -r D_1 \Delta \frac{\widetilde{U}^{n+1}+U^n}{2}-r f\left(\widehat{U}^{n+\frac{1}{2}}, \widehat{V}^{n+\frac{1}{2}}\right) +S_U\left(\frac{\widetilde{U}^{n+1}+U^n}{2}-\widehat{U}^{n+\frac{1}{2}}\right), 
\end{dcases}
\end{align}
and
\begin{align}\label{{2nd-SAV-GM-systems-Lagran-ori-11}}
\begin{dcases}
\tau \frac{\widetilde{V}^{n+1}-V^n}{\Delta t}=\frac{-\nu^{n+\frac{1}{2}}}{q},\\
\nu^{n+\frac{1}{2}}=  -q D_2 \Delta \frac{\widetilde{V}^{n+1}+V^n}{2}-q g\left(\widehat{U}^{n+\frac{1}{2}}, \widehat{V}^{n+\frac{1}{2}}\right)  +S_V\left(\frac{\widetilde{V}^{n+1}+V^n}{2}-\widehat{V}^{n+\frac{1}{2}}\right) .
\end{dcases}
\end{align}
where $\widehat{U} ^{n+\frac12},\ \widehat{V} ^{n+\frac12}$ are explicit $\mathcal{O}(\Delta t^2)$ approximations.

{\bf{Step 2.}} To enforce the original discrete pseudo-energy law, we introduce the Lagrange multiplier $\hat{\xi}^{n+1}$ and solve $\left(U^{n+1},V^{n+1},\lambda_U^{n+1},\lambda_V^{n+1},\hat\xi^{n+1}\right)$ from
\begin{align}\label{2nd-SAV-GM-systems-Lagran-ori-2}
 \begin{dcases}
\frac{\left(U^{n+1}(\boldsymbol{z})-\widetilde{U}^{n+1}(\boldsymbol{z})\right)}{\Delta t}=\lambda_{U}^{n+1}(\boldsymbol{z}) +\hat{\xi}^{n+1}, &\forall \boldsymbol{z} \in \Sigma_N,\\
\frac{\tau\left(V^{n+1}(\boldsymbol{z})-\widetilde{V}^{n+1}(\boldsymbol{z})\right)}{\Delta t}=\lambda_{V}^{n+1}(\boldsymbol{z}) h^{\prime}\left(V^{n+1}(\boldsymbol{z})\right)+\hat{\xi}^{n+1}, &\forall \boldsymbol{z} \in \Sigma_N,\\
\lambda_{U}^{n+1}(\boldsymbol{z}) \geq 0, U^{n+1}(\boldsymbol{z}) \geq 0, \lambda_{U}^{n+1}(\boldsymbol{z}) U^{n+1}(\boldsymbol{z})=0,  &\forall \boldsymbol{z} \in \Sigma_N, \\
 \lambda_{V}^{n+1}(\boldsymbol{z}) \geq 0, h\left(V^{n+1}(\boldsymbol{z})\right) \geq 0, \lambda_{V}^{n+1}(\boldsymbol{z}) h\left(V^{n+1}(\boldsymbol{z})\right)=0, &\forall \boldsymbol{z} \in \Sigma_N, \\
 \frac{E^{n+1}-E^n}{\Delta t}=-\frac1r\|\mu ^{n+\frac12}\|^2+\frac{1}{q\tau}\|\nu ^{n+\frac12}\|^2.
\end{dcases}
\end{align}

\begin{remark}
The conditions $p+1=r$ and $q+1=s$ are required for the skew-gradient structure and the associated pseudo-energy law, but they are not needed for the bound-preserving projection. Therefore, for general Gierer--Meinhardt systems that do not satisfy these relations, the
Lagrange-multiplier projection can still be applied to enforce the prescribed bounds, whereas the pseudo-energy-law-preserving correction should be treated separately.
\end{remark}

\section{Discrete pseudo-energy law and implementation}
In this section, we present the pseudo-energy law and the implementation details for the constructed Schemes III-IV. The schemes are constructed so that the following discrete energy identities hold.
\begin{align}
E_N^{n+1}-E_N^n
&=
\Delta t\left(
-\frac1r\|\mu^{n+1}\|^2
+\frac{1}{q\tau}\|\nu^{n+1}\|_N^2
\right), \ \  \text{for Scheme III}
\label{dis-energy-1-order}
\\
E_N^{n+1}-E_N^n
&=
\Delta t\left(
-\frac1r\|\mu^{n+\frac12}\|^2
+\frac{1}{q\tau}\|\nu^{n+\frac12}\|_N^2
\right), \ \text{for Scheme IV}
\label{dis-energy-2-order}
\end{align}
For \(U_N,V_N\in V_N\), define the discrete pseudo-energy by
$$
E_N[U_N,V_N]
:=
\frac{rD_1}{2}\|\nabla U_N\|_N^2
-\frac{qD_2}{2}\|\nabla V_N\|_N^2
-\langle H(U_N,V_N),1\rangle_N .
$$
In order to solve the above system, we denote
$$\begin{aligned}
&\eta_U^{n+1}:=\Delta t\xi_N^{n+1},\quad\eta_V^{n+1}:=\Delta t/\tau\xi_N^{n+1}\quad \text{for the first-order scheme}\\
&\eta_U^{n+1}:=\Delta t\hat{\xi}_N^{n+1},\quad\eta_V^{n+1}:=\Delta t/\tau\hat{\xi}_N^{n+1}\quad \text{for the second-order scheme}
\end{aligned}$$

We present the implementation of the first-order scheme here, the second-order scheme can be implemented analogously. We rewrite \eqref{SAV-GM-systems-Lagran-ori-2} as
\begin{equation*}
\begin{dcases}
  \frac{\left(U_N^{n+1}(\boldsymbol{z})-\left(\widetilde{U}_N^{n+1}(\boldsymbol{z})+\eta_U^{n+1}\right)\right)}{\Delta t}=\lambda_{U,N}^{n+1}(\boldsymbol{z}),\\
\frac{\tau\left(V_N^{n+1}(\boldsymbol{z})-\left(\widetilde{V}_N^{n+1}(\boldsymbol{z})+\eta_V^{n+1}\right)\right)}{\Delta t}=\lambda_{V,N}^{n+1}(\boldsymbol{z}) h^{\prime}\left(V_N^{n+1}(\boldsymbol{z})\right),\quad\forall \boldsymbol{z} \in \Sigma_N.
\end{dcases}
\end{equation*}
For a prescribed scalar correction, the KKT conditions can be solved
pointwise as
\begin{align*}
U_N^{n+1}(z)=
\max\{\widetilde U_N^{n+1}(z)+\eta_U^{n+1},0\},\quad V_N^{n+1}(z)=
\max\{\widetilde V_N^{n+1}(z)+\eta_V^{n+1},a\},
\end{align*}
with $z\in\Sigma_N$. The corresponding multipliers are recovered directly from the
correction equations.

These nodal values uniquely determine elements of $V_N$. Equivalently, the interior LGL grid \(\Sigma_N\) is unisolvent
for \(V_N\): if \(w_N\in V_N\) and
\(w_N(z)=0\) for every \(z\in\Sigma_N\), then
\(w_N\equiv0\) in \(\Omega\).
%
%
For prescribed shifts $\eta_U,\eta_V$, let
$U_N^{n+1}(\cdot;\eta_U)$ and
$V_N^{n+1}(\cdot;\eta_V)$ denote the corresponding nodally projected
states defined above. And we write $E_N^n:=E_N[U_N^n,V_N^n]$. For the first-order scheme,
the scalar residual is
\begin{align*}
F_n(\xi)
=
E_N\!\left[
U_N^{n+1}(\cdot;\Delta t\,\xi),
V_N^{n+1}\!\left(\cdot;\frac{\Delta t}{\tau}\xi\right)
\right]
-E_N^n
+\frac{\Delta t}{r}\|\mu^{n+1}\|_N^2
-\frac{\Delta t}{q\tau}\|\nu^{n+1}\|_N^2.
\end{align*}
The correction parameter is determined by
$F_n(\xi_N^{n+1})=0$.

For Scheme~IV, we analogously define
\begin{align*}
F_n^{(2)}(\xi)
=
E_N\!\left[
U_N^{n+1}(\cdot;\Delta t\,\xi),
V_N^{n+1}\!\left(\cdot;\frac{\Delta t}{\tau}\xi\right)
\right]
-E_N^n
+\frac{\Delta t}{r}\|\mu^{n+\frac12}\|_N^2
-\frac{\Delta t}{q\tau}\|\nu^{n+\frac12}\|_N^2.
\end{align*}If $F_n^{(2)}(0)=0$, we set
$\widehat\xi_N^{n+1}=0$. Otherwise, define
\begin{align*}
\xi_{n,*}
=
-\frac{2F_n^{(2)}(0)}
       {(F_n^{(2)})'(0)}
\end{align*}
and apply a safeguarded secant method on $J_n:=[\min\{0,\xi_{n,*}\},\max\{0,\xi_{n,*}\}]$. In practical computations, the equality
$F_n^{(2)}(0)=0$ and the convergence of the scalar solver
are tested using a prescribed tolerance $\mathrm{tol}_F$.
Consequently, the computed discrete pseudo-energy identity is
satisfied up to the scalar-solver tolerance.  Under the assumptions of Section \ref{section3-1}, the interval $J_n$
 is proved to be a valid bracketing interval containing a unique local root. 
 
\subsection{Error analysis}\label{section3-1}

We establish a conditional error estimate for the second-order scheme
\eqref{2nd-SAV-GM-systems-Lagran-ori-1}--\eqref{2nd-SAV-GM-systems-Lagran-ori-2}.
Throughout this subsection, we assume $p+1=r,\ q+1=s,\ D_1,\ D_2>0$, and $\Omega=(-1,1)^d,\ 1\le d\le2$. We first record the finite-time separation property of the exact solution.

The following finite-time separation estimate follows from the
comparison argument of \cite[Theorem~2.2]{WangWang2026TGM}, with the
time-dependent subsolution formulation of
\cite[Corollary~2.1]{WangWang2026TGM}.  We record the resulting bounds
needed in the error analysis.
\begin{lmm}\label{lem:finite-time-separation}
Let $(U,V)$ be a classical solution of the GM system on
$\overline{\Omega}\times[0,T]$ with initial data $U_0,V_0$, and define
$$
u_*:=\min_{x\in\overline{\Omega}}U_0(x),
\qquad
v_*:=\min_{x\in\overline{\Omega}}V_0(x).
$$
Assume that $u_*,\ v_*>0,\quad \alpha_2\ge 0.$
Then
$$
U(x,t)
\ge
u_*e^{-t}+\alpha_2(1-e^{-t})
\ge
u_*e^{-T},
\qquad
V(x,t)\ge v_*e^{-t/\tau},
\qquad
(x,t)\in\overline{\Omega}\times[0,T].
$$
In addition, if $0<a<v_*e^{-T/\tau}$,
we have
$$
U(x,t)\ge\delta_U,
\qquad
V(x,t)\ge a+\delta_V,
$$
where
$\delta_U:=u_*e^{-T}>0,\ \delta_V:=v_*e^{-T/\tau}-a>0.$
\end{lmm}

\begin{proof}
Indeed, with
$$\underline U(t)=u_*e^{-t}+\alpha_2(1-e^{-t}),
\qquad
\underline V(t)=v_*e^{-t/\tau},$$
we have
$$\underline U'=-\underline U+\alpha_2,
\qquad
\tau\underline V'=-\underline V.$$
Since the reaction terms $U^p/V^q$ and $U^r/V^s$ are nonnegative
on the positive region, $\underline U$ and $\underline V$ are
subsolutions of the two GM equations. The comparison principle
therefore gives
$$U(x,t)\ge\underline U(t),\qquad V(x,t)\ge\underline V(t)$$
on $[0,T]$. The asserted finite-time bounds follow immediately from
$\alpha_2\ge0$ and $0<a<v_*e^{-T/\tau}$.
\end{proof}

We use the Ritz projection
$\Pi_N:H^1(\Omega)\to{\bs V}_{\!N}$ defined by
\begin{equation}\label{project-operator}
(\nabla(v-\Pi_Nv),\nabla\chi_N)=0
\quad\forall\chi_N\in{\bs V}_{\!N},
\qquad
(v-\Pi_Nv,1)=0 .
\end{equation}
Set
$$\mathfrak q_N(w,\chi_N):=(w,\chi_N)_N-(w,\chi_N).$$
For $l>d$, the standard Legendre--LGL estimates
\cite[Chapters~5--7]{canuto2006spectral} give
\begin{align}
\|v-\Pi_Nv\|_{H^s}
&\le CN^{s-l}\|v\|_{H^l},\quad0\le s\le1,
\label{project-operator-error}\\
\|v-\Pi_Nv\|_N
&\le CN^{-l}\|v\|_{H^l},
\label{project-operator-discrete-error}\\
\|v-\Pi_Nv\|_{L^\infty}
&\le CN^{d-l}\|v\|_{H^l},
\label{project-operator-Linfty-error}
\end{align}
together with
\begin{align}
\|v_N\|^2&\le\|v_N\|_N^2\le C\|v_N\|^2,
\label{disc-inner-product}\\
|\mathfrak q_N(w,\chi_N)|
&\le CN^{-l}\|w\|_{H^l}\|\chi_N\|_N,
\label{quadrature-consistency}\\
\|w_N\|_{4,N}
&\le C(\|w_N\|_N+\|\nabla w_N\|),
\label{discrete-H1-L4}\\
\|w_N\|_{L^\infty}
&\le CN^d\|w_N\|_N.
\label{inverse-estimate}
\end{align}

Set
$$
\begin{aligned}
W_{N,U}^{1}
:=\frac{U_N^1-U_N^0}{\Delta t},\ 
W_{N,V}^{1}:=\frac{V_N^1-V_N^0}{\Delta t},
\quad
W_{N,U}^{2}:=\frac{\widetilde U_N^2-U_N^1}{\Delta t},\ 
W_{N,V}^{2}:=\frac{\widetilde V_N^2-V_N^1}{\Delta t},
\end{aligned}
$$
where
$(\widetilde U_N^2,\widetilde V_N^2)$
is the first second-order predictor generated from the prescribed
starting values.
\begin{assumption}\label{ass:error}
Let $T>0$, $t^n=n\Delta t$, and
$N_T=T/\Delta t\in\mathbb N$. Assume $l>2$ and
$$
U,V\in
C^3([0,T];L^2(\Omega))
\cap
C^2([0,T];H^l(\Omega)).
$$
Assume also the hypotheses of
Lemma~\ref{lem:finite-time-separation}, and let
$0\le S_U,S_V\le S_*$, where $S_*>0$ is independent of
$N$ and $\Delta t$.


The starting values are generated by an $H^1$-stable second-order
initialization and satisfy
\begin{align}
&\|\Pi_N U(t^j)-U_N^j\|_N
+\|\Pi_N V(t^j)-V_N^j\|_N
\le C\bigl(\Delta t^2+N^{-l}\bigr),
\qquad j=0,1,
\label{starting-accuracy}\\
& \max_{j=1,2}
\left(
\|W_{N,U}^j\|_{H^1}
+\|W_{N,V}^j\|_{H^1}
\right)
\le C_{\rm st},
\label{starting-H1-bound}
\end{align}
where $C$ and $C_{\rm st}$ are independent of $N$ and $\Delta t$.\end{assumption}
We introduce the extrapolated states, errors, and bootstrap set needed below.
By Lemma~~\ref{lem:finite-time-separation},
\eqref{project-operator-Linfty-error}, and second-order extrapolation,
the projected exact states remain uniformly separated and bounded for
sufficiently large $N$ and small $\Delta t$.
For $j\ge1$, set
\begin{align*}
\widehat U_N^{j+\frac12}
&:=\frac32U_N^j-\frac12U_N^{j-1},
&
\widehat V_N^{j+\frac12}
&:=\frac32V_N^j-\frac12V_N^{j-1},\\
\widehat U(t^{j+\frac12})
&:=\frac32U(t^j)-\frac12U(t^{j-1}),
&
\widehat V(t^{j+\frac12})
&:=\frac32V(t^j)-\frac12V(t^{j-1}).
\end{align*}
For a fixed second-order step $n$ and a constant $M>0$, independent of $N$ and $\Delta t$, we additionally use the bootstrap condition
\begin{align}\label{bootstrap-assumption}
&\nonumber\|U_N^j\|_{L^\infty}
+
\|V_N^j\|_{L^\infty}
\le M,
\qquad
U_N^j(x)\ge \frac{\delta_U}{4},
\qquad
V_N^j(x)\ge a+\frac{\delta_V}{4},
\\
&\|\widehat U_N^{j+\frac12}\|_{L^\infty}
+
\|\widehat V_N^{j+\frac12}\|_{L^\infty}
\le M,
\qquad
\widehat U_N^{j+\frac12}(x)\ge \frac{\delta_U}{4},
\qquad
\widehat V_N^{j+\frac12}(x)\ge a+\frac{\delta_V}{4},
\end{align}
for $x\in\bar\Omega$, $0\le j\le n$ in the first line, and
$1\le j\le n$ in the second line.
Under \eqref{bootstrap-assumption}, the exact solution, the projected exact
solution, the numerical solution,
and the extrapolated numerical states all remain in a common compact subset of
the admissible region. Consequently, the nonlinear functions $f$ and $g$
are uniformly Lipschitz continuous on this set.

For $0\le j\le N_T$, define
\begin{align*}\hat e_{N,U}^j=\Pi_NU(t^j)-U_N^j,\qquad
\hat e_{N,V}^j=\Pi_NV(t^j)-V_N^j.\end{align*}
For $1\le n\le N_T-1$, define the predictor errors by
\begin{align*}
\tilde e_{N,U}^{n+1}
:=
\Pi_NU(t^{n+1})-\widetilde U_N^{n+1},
\qquad
\tilde e_{N,V}^{n+1}
:=
\Pi_NV(t^{n+1})-\widetilde V_N^{n+1}.
\end{align*}
Furthermore, define the extrapolated errors
\begin{align*}
\widehat e_{N,U}^{n+\frac12}
:=
\frac32\hat e_{N,U}^{n}
-\frac12\hat e_{N,U}^{n-1},
\qquad
\widehat e_{N,V}^{n+\frac12}
:=
\frac32\hat e_{N,V}^{n}
-\frac12\hat e_{N,V}^{n-1}.
\end{align*}
For later use, define
\begin{align*}
Z_{N,U}^{n+\frac12}
=
\Pi_N\left(
\frac{U(t^{n+1})+U(t^n)}2
-\widehat U(t^{n+\frac12})
\right),
\end{align*}
and define $Z_{N,V}^{n+\frac12}$ analogously. Define
\begin{align*}
\mathcal E^n
:=
r\|\hat e_{N,U}^{n}\|_N^2
+
q\tau\|\hat e_{N,V}^{n}\|_N^2,\qquad
\widetilde{\mathcal E}^{n+1}
:=
r\|\tilde e_{N,U}^{n+1}\|_N^2
+
q\tau\|\tilde e_{N,V}^{n+1}\|_N^2 .
\end{align*}
We also set
\begin{align*}
m_{N,U}^{n+\frac12}:=
\frac12\left(
\tilde e_{N,U}^{n+1}+\hat e_{N,U}^{n}
\right),\qquad
m_{N,V}^{n+\frac12}:=
\frac12\left(
\tilde e_{N,V}^{n+1}+\hat e_{N,V}^{n}
\right).
\end{align*}

Let $\mathscr C_{N,U}^{n+\frac12}$ and
$\mathscr C_{N,V}^{n+\frac12}$ denote the consistency residuals
obtained by inserting the Ritz-projected exact solution into the two
predictor equations. Standard projection, quadrature, and
second-order Taylor estimates, together with the local Lipschitz
continuity of $f$ and $g$ on the separated compact set, give
\begin{align}\label{consistency-functional-bound}
|\mathscr C_{N,U}^{n+\frac12}(\phi)|
+
|\mathscr C_{N,V}^{n+\frac12}(\psi)|
\le
C(\Delta t^2+N^{-l})
(\|\phi\|_N+\|\psi\|_N)
+
C\Delta t^2
(\|\nabla\phi\|+\|\nabla\psi\|).
\end{align}
Moreover,
\begin{align}\label{Z-consistency-bound}
\|Z_{N,U}^{n+\frac12}\|_N+
\|Z_{N,V}^{n+\frac12}\|_N
\le C(\Delta t^2+N^{-l}).
\end{align}
\vspace{-3mm}
\begin{lmm}\label{lem:preliminary-estimates}
Fix positive constant $C_E>0$, a sufficiently small constant $c_B=c_B(C_E)>0$, and $\rho_0>0$.
Suppose that Assumption~\ref{ass:error} and the bootstrap condition
\eqref{bootstrap-assumption} hold up to time level $n$, and that
$$
\max\{\mathcal E^n,\mathcal E^{n-1}\}
\le
C_E(\Delta t^2+N^{-l})^2,
\qquad
N^d(\Delta t^2+N^{-l})\le c_B.
$$
Assume further that all preceding correction parameters satisfy
$\widehat{\xi}_N^j\in\mathcal I_0=[-\rho_0,\rho_0],
\ 2\le j\le n,$
and that the corresponding nodal projections remain inactive. Then, for sufficiently small $\Delta t$, the following assertions hold.

i). The predictor error satisfies
\begin{align}
&\widetilde{\mathcal E}^{\,n+1}
+
\Delta t\left(
rD_1\|\nabla m_{N,U}^{n+\frac12}\|^2
+
qD_2\|\nabla m_{N,V}^{n+\frac12}\|^2
\right)\nonumber\\
&\le
(1+C_P\Delta t)\mathcal E^n
+
C_P\Delta t\,\mathcal E^{n-1}
+
C_P\Delta t(\Delta t^4+N^{-2l}).
\label{predictor-estimate}
\end{align}

ii). There exist constants $M_c\ge M$,
independent of $C_E$, $n$, $N$, and $\Delta t$, such that
\begin{align}\label{predictor-compact-bounds}
\frac{\delta_U}{4}
\le
\widetilde U_N^{n+1}(z)
\le M_c,
\qquad
a+\frac{\delta_V}{4}
\le
\widetilde V_N^{n+1}(z)
\le M_c,
\end{align}
for all $z\in\overline{\Sigma}_N$.
The segment joining
$(U_N^n,V_N^n)$ and
$(\widetilde U_N^{n+1},\widetilde V_N^{n+1})$
satisfies the same bounds. Moreover, for every $\xi\in\mathcal I_0$,
\begin{align}\label{local-corrected-states}
U_\xi:=\widetilde U_N^{n+1}+\Delta t\,\xi,
\qquad
V_\xi:=\widetilde V_N^{n+1}
+\frac{\Delta t}{\tau}\xi
\end{align}
satisfy
\begin{align}\label{correction-compact-bounds}
\frac{\delta_U}{8}\le U_\xi(z)\le 2M_c,
\qquad
a+\frac{\delta_V}{8}\le V_\xi(z)\le 2M_c.
\end{align}
Consequently, the nodal projections remain inactive for
$\xi\in\mathcal I_0$.

iii). The predictor increments satisfy
\begin{align}
\max_{1\le j\le n}
\left(
\left\|
\frac{\widetilde U_N^{j+1}-U_N^j}{\Delta t}
\right\|_{4,N}
+
\left\|
\frac{\widetilde V_N^{j+1}-V_N^j}{\Delta t}
\right\|_{4,N}
\right)
\le C_W,
\label{predictor-increment-bound}
\end{align}
where $C_W$ is independent of $n$, $N$, and $\Delta t$.
\end{lmm}
\begin{proof}
\emph{Step 1:}
Subtracting the predictor equations from the
Ritz-projected continuous equations, testing with
$2\Delta t\,m_{N,U}^{n+\frac12}$ and
$2\Delta t\,m_{N,V}^{n+\frac12}$, and using
\eqref{consistency-functional-bound}, the local Lipschitz continuity of $f$ and $g$,
Young's inequality, and the bootstrap condition, yields
\begin{align*}
&\widetilde{\mathcal E}^{n+1}
+\frac{\Delta t}{2}
\left(
rD_1\|\nabla m_{N,U}^{n+\frac12}\|^2
+qD_2\|\nabla m_{N,V}^{n+\frac12}\|^2
\right)\\
&\le\mathcal E^n+C\Delta t
\left(
\widetilde{\mathcal E}^{n+1}
+\mathcal E^n+\mathcal E^{n-1}
+\Delta t^4+N^{-2l}
\right).
\end{align*}
After absorbing the term containing
$\widetilde{\mathcal E}^{\,n+1}$, we obtain \eqref{predictor-estimate}.

\emph{Step 2: }
By \eqref{predictor-estimate} and the energy barrier,
$$
\widetilde{\mathcal E}^{n+1}
\le C_B(C_E)\varepsilon_{N,\Delta t}^2,
$$
Here $c_B(C_E)$ denotes a fixed constant depending on $C_E$ and
the fixed problem data, but independent of $n$, $N$, and $\Delta t$. Hence \eqref{inverse-estimate} and
$N^d\varepsilon_{N,\Delta t}\le c_B(C_E)$ yield
\eqref{predictor-compact-bounds}; after possibly reducing $\Delta t$,
the same follows for the correction-dependent functions in
\eqref{correction-compact-bounds}.

\emph{Step 3:}
Define $W_{N,U}^{j+1}:=\frac{\widetilde U_N^{j+1}-U_N^j}{\Delta t},
\ W_{N,V}^{j+1}:=\frac{\widetilde V_N^{j+1}-V_N^j}{\Delta t}.$
Testing the predictor equations with constants gives uniformly bounded
means. Since all preceding corrections are inactive, subtracting two
consecutive predictor equations gives
$$
G^{j+1}-G^j
\le
C\Delta t(1+G^j+G^{j-1}),
$$
where $G^j=rD_1\|\nabla W_{N,U}^j\|^2+qD_2\|\nabla W_{N,V}^j\|^2.$ 
The discrete Gronwall inequality, the starting estimate
\eqref{starting-H1-bound}, and the discrete embedding \eqref{discrete-H1-L4} yield
\eqref{predictor-increment-bound}.
\end{proof}
By definition, $F_n^{(2)}(0)$ is the residual of the second-order discrete
energy balance \eqref{dis-energy-2-order} when the correction shifts are set
to zero.
\begin{lmm}
\label{lem:zero-shift-residual}
Under the hypotheses of Lemma~\ref{lem:preliminary-estimates}, the zero-shift residual
satisfies
\begin{equation}\label{Fn-zero-residual}
|F_n^{(2)}(0)|
\le C\Delta t
\left[
(\mathcal E^n)^{1/2}
+
(\mathcal E^{n-1})^{1/2}
+
\Delta t^2
+
N^{-l}
\right].
\end{equation}
\end{lmm}

\begin{proof}
By part~(ii) of Lemma~\ref{lem:preliminary-estimates}, the active set is empty at zero correction.
Thus
$$
U_N^{n+1}(\cdot;0)=\widetilde U_N^{n+1},
\qquad
V_N^{n+1}(\cdot;0)=\widetilde V_N^{n+1},
$$
and no cut-off or active-set contribution is present in \(F_n^{(2)}(0)\).
Set $\delta U_N=\widetilde U_N^{n+1}-U_N^n,
\ \delta V_N=\widetilde V_N^{n+1}-V_N^n,$
and introduce the segment and its midpoint
$$
\begin{aligned}
U_s&=U_N^n+s\delta U_N,
&V_s&=V_N^n+s\delta V_N,
\qquad 0\le s\le1,\\
\mathcal M_{N,U}^{n+\frac12}
&=\frac{\widetilde U_N^{n+1}+U_N^n}{2},
&
\mathcal M_{N,V}^{n+\frac12}
&=\frac{\widetilde V_N^{n+1}+V_N^n}{2}.
\end{aligned}
$$
Since $H_U=rf$ and $H_V=-qg$, equivalently,
$({-H})_U=-rf$ and $({-H})_V=qg$, the exact increment formula for the
potential and quadratic gradient terms, together with the two predictor
equations, gives
\begin{equation}\label{Fn-zero-exact-identity}
\begin{aligned}
F_n^{(2)}(0)
={}&
r\left(
f(\widehat U_N^{n+\frac12},\widehat V_N^{n+\frac12})
-
\int_0^1f(U_s,V_s)\,ds,
\delta U_N
\right)_N
\\
&+
q\left(
\int_0^1g(U_s,V_s)\,ds
-
g(\widehat U_N^{n+\frac12},\widehat V_N^{n+\frac12}),
\delta V_N
\right)_N
\\
&-
S_U\left(
\mathcal M_{N,U}^{n+\frac12}
-
\widehat U_N^{n+\frac12},
\delta U_N
\right)_N+
S_V\left(
\mathcal M_{N,V}^{n+\frac12}
-
\widehat V_N^{n+\frac12},
\delta V_N
\right)_N .
\end{aligned}
\end{equation}
The quadratic gradient contributions cancel exactly against those in
the predictor equations.

Applying part~(iii) of Lemma~\ref{lem:preliminary-estimates}, followed by
the discrete H\"older inequality, gives
$$
\|\delta U_N\|_N+\|\delta V_N\|_N
+
\|\delta U_N\|_{4,N}+\|\delta V_N\|_{4,N}
\le C\Delta t.
$$
By part~(ii) of Lemma~\ref{lem:preliminary-estimates},
$f$ and $g$ have uniform $C^2$ bounds along the segment. Taylor's formula about
$\mathcal M_{N,U}^{n+\frac12}$,
$\mathcal M_{N,V}^{n+\frac12}$,
followed by integration in $s$, cancels the terms that are odd in
$s-\frac12$ and yields
\begin{align*}
&\left\|
\int_0^1 f(U_s,V_s)\,ds
-
f\left(
\mathcal M_{N,U}^{n+\frac12},
\mathcal M_{N,V}^{n+\frac12}
\right)
\right\|_N\\
&\quad+
\left\|
\int_0^1 g(U_s,V_s)\,ds
-
g\left(
\mathcal M_{N,U}^{n+\frac12},
\mathcal M_{N,V}^{n+\frac12}
\right)
\right\|_N
\le C\Delta t^2 .
\end{align*}
By the definitions of
$m_{N,U}^{n+\frac12}$, $m_{N,V}^{n+\frac12}$,
the extrapolated errors, and
\eqref{Z-consistency-bound}--\eqref{predictor-estimate},
\begin{align*}
\|\mathcal M_{N,U}^{n+\frac12}-\widehat U_N^{n+\frac12}\|_N
+
\|\mathcal M_{N,V}^{n+\frac12}-\widehat V_N^{n+\frac12}\|_N
\le
C\left((\mathcal E^n)^{1/2}+(\mathcal E^{n-1})^{1/2}
+\Delta t^2+N^{-l}\right).
\end{align*}
The nodal Lipschitz estimates for $f$ and $g$,
\eqref{Fn-zero-exact-identity},
and the Cauchy--Schwarz inequality therefore yield
$$
|F_n^{(2)}(0)|
\le
C\big(\|\delta U_N\|_N+\|\delta V_N\|_N\big)
\left[
(\mathcal E^n)^{1/2}
+
(\mathcal E^{n-1})^{1/2}
+
\Delta t^2+N^{-l}
\right].
$$
Using \eqref{predictor-increment-bound} proves
\eqref{Fn-zero-residual}.
\end{proof}
Define
\begin{align*}
\Gamma(t)
:=
-r\bigl(f(U(t),V(t)),1\bigr)
+
\frac{q}{\tau}\bigl(g(U(t),V(t)),1\bigr).
\label{continuous-transversality}
\end{align*}
For the local solvability of the scalar correction equation,
assume
\begin{align}
\inf_{0\le t\le T}|\Gamma(t)|
\ge c_\Gamma>0.
\label{transversality-condition}
\end{align}

\begin{lmm}\label{lem:eta-estimate}
Assume the hypotheses of Lemma~\ref{lem:zero-shift-residual} and
\eqref{transversality-condition}, and set
$$
\beta_n
=
(\mathcal E^n)^{1/2}
+
(\mathcal E^{n-1})^{1/2}
+\Delta t^2+N^{-l}.
$$
There exist $\beta_0,\Delta t_F>0$ such that, if
$\beta_n\le\beta_0$ and $\Delta t\le\Delta t_F$, then
$J_n\subset\mathcal I_0$ and $F_n^{(2)}$ has a unique root
$\widehat\xi_N^{n+1}\in J_n$. Moreover,
\begin{align*}
|\widehat\xi_N^{n+1}|
\le C\beta_n,
\qquad
|\eta_U^{n+1}|^2+|\eta_V^{n+1}|^2
\le
C\Delta t^2
\left(
\mathcal E^n+\mathcal E^{n-1}
+\Delta t^4+N^{-2l}
\right).
\end{align*}
If $F_n^{(2)}(0)\ne0$, the endpoints of $J_n$ have opposite residual
signs.
\end{lmm}
\begin{proof}
For $\xi\in \mathcal I_0$, part~(ii) of Lemma~\ref{lem:preliminary-estimates}
implies that the active set is empty. Hence
$$
\begin{aligned}
(F_n^{(2)})'(\xi)
=
\Delta t\left[
-r\big(f(U_\xi,V_\xi),1\big)_N
+
\frac q\tau\big(g(U_\xi,V_\xi),1\big)_N
\right],
\end{aligned}
$$
where $U_\xi,V_\xi$ are defined in
\eqref{local-corrected-states}.
The constant shifts do not change the gradient part of the pseudo-energy.

At $\xi=0$, set
$$
\Gamma_n
:=
-r\bigl(
f(\widetilde U_N^{n+1},\widetilde V_N^{n+1}),1
\bigr)_N
+
\frac{q}{\tau}\bigl(
g(\widetilde U_N^{n+1},\widetilde V_N^{n+1}),1
\bigr)_N .
$$
Then $(F_n^{(2)})'(0)=\Delta t\,\Gamma_n$. By the local Lipschitz
continuity of $f$ and $g$, the projection estimates,
\eqref{quadrature-consistency}, and \eqref{predictor-estimate},
$$
|\Gamma_n-\Gamma(t^{n+1})|
\le
C\left(
\|\tilde e_{N,U}^{n+1}\|_N
+
\|\tilde e_{N,V}^{n+1}\|_N
+
N^{-l}
\right)
\le C\beta_n .
$$
Choosing $\beta_0$ sufficiently small, the exact nondegeneracy condition
\eqref{transversality-condition} therefore gives
\begin{equation}\label{Fn-nondegeneracy}
\left|(F_n^{(2)})'(0)\right|
=
\Delta t|\Gamma_n|
\ge
\frac{c_\Gamma}{2}\Delta t .
\end{equation}

The uniform bounds \eqref{correction-compact-bounds} imply that $f$ and
$g$ have uniform $C^2$-bounds along these shifted states.
Differentiating once more gives
\begin{equation}\label{Fn-second-derivative}
\sup_{\xi\in\mathcal I_0}
\left|(F_n^{(2)})''(\xi)\right|
\le C_F\Delta t^2,
\end{equation}
where $C_F$ is uniform in $n$, $N$, and $\Delta t$.

Write $a_n=(F_n^{(2)})'(0)$ and $b_n=F_n^{(2)}(0)$. If $b_n=0$, then $\widehat\xi_N^{n+1}=0$, and local uniqueness follows
from \eqref{Fn-nondegeneracy}--\eqref{Fn-second-derivative}.
Assume henceforth that $b_n\ne0$ and set
$
\xi_*=-\frac{2b_n}{a_n},
\ 
R_n=\frac{2|b_n|}{|a_n|}.
$
By \eqref{Fn-nondegeneracy} and Lemma~\ref{lem:zero-shift-residual},
$$
R_n\le C\beta_n.
$$
Reducing $\beta_0$, if necessary, and then choosing $\Delta t$
sufficiently small, we have
$R_n\le\rho_0$ and $C_F\Delta t R_n\le c_\Gamma/4$. Then
\eqref{Fn-nondegeneracy} and \eqref{Fn-second-derivative} imply
$$
\left|(F_n^{(2)})'(\xi)-a_n\right|
\le \frac12|a_n|,
\qquad |\xi|\le R_n.
$$
Thus $F_n^{(2)}$ is strictly monotone on $[-R_n,R_n]$. Taylor's formula
at $\xi_*$ gives
$$
F_n^{(2)}(\xi_*)
=
-b_n
+
\frac12(F_n^{(2)})''(\theta_n\xi_*)\xi_*^2
$$
for some $\theta_n\in(0,1)$. After a further reduction of
$\beta_0$ and the upper bound on $\Delta t$, the last term has magnitude
at most $|b_n|/2$; here we used
\eqref{Fn-nondegeneracy} to bound it by $C|b_n|^2$.
Therefore, $F_n^{(2)}(0)=b_n$ and
$F_n^{(2)}(\xi_*)$ have opposite signs. 
Since \(J_n\) is precisely the interval with endpoints
\(0\) and \(\xi_{n,*}=\xi_*\), and
\(|\xi_*|=R_n\le\rho_0\), we have
$$
J_n\subset[-R_n,R_n]\subset \mathcal I_0.
$$
Therefore,
$$
F_n^{(2)}(0)F_n^{(2)}(\xi_{n,*})<0,
$$
and the intermediate value theorem gives a root
\(\widehat{\xi}_N^{n+1}\in J_n\). The strict monotonicity of
\(F_n^{(2)}\) on \([-R_n,R_n]\) implies that this root is
unique in \(J_n\).
In particular,
$$
|\widehat\xi_N^{n+1}|
\le R_n
\le C\beta_n.
$$
By the definition of the correction shifts,
\begin{equation}\label{eta-bound}
|\eta_U^{n+1}|+|\eta_V^{n+1}|
\le
C\Delta t\,\beta_n.
\end{equation}
Squaring \eqref{eta-bound} yields the desired result.
\end{proof}

We are now ready to establish the main error estimate.
\begin{thm}
\label{thm:error}
Under Assumption~\ref{ass:error} and the transversality condition
\eqref{transversality-condition}, then there exist constants
$\Delta t_0>0$, $N_0\in\mathbb N$, and $c_0>0$ such that, whenever
\[
0<\Delta t\le \Delta t_0,
\qquad
N\ge N_0,
\qquad
N^d\bigl(\Delta t^2+N^{-l}\bigr)\le c_0,
\]
the scalar correction equation admits, at each second-order time step, a
unique root in the bracketing interval $J_n$ constructed in
Lemma~\ref{lem:eta-estimate}. Selecting this root renders the scheme
\eqref{2nd-SAV-GM-systems-Lagran-ori-1}--\eqref{2nd-SAV-GM-systems-Lagran-ori-2}
well defined on $[0,T]$. Moreover, we have
\begin{align*}
\max_{0\le n\le N_T}
\Bigl(
&\|U(t^n)-U_N^n\|
+\|V(t^n)-V_N^n\| \\
&+\|U(t^n)-U_N^n\|_N
+\|V(t^n)-V_N^n\|_N
\Bigr)
\le
C\bigl(\Delta t^2+N^{-l}\bigr),
\end{align*}
and
\[
\max_{1\le n\le N_T-1}
\left(
|\eta_U^{n+1}|+|\eta_V^{n+1}|
\right)
\le
C\Delta t\bigl(\Delta t^2+N^{-l}\bigr).
\]
Here and throughout, $C>0$ denotes a generic constant independent of
$N$ and $\Delta t$.
\end{thm}

\begin{proof}
Let $C_{\rm ini}>0$ be such that the starting assumptions give
\begin{equation}\label{initial-energy-bound}
\mathcal E^0+\mathcal E^1
\le
C_{\rm ini}(\Delta t^2+N^{-l})^2 .
\end{equation}
Let $C_P>0$ denote the fixed constant in
\eqref{predictor-estimate}. Under the assumptions of
Lemma~\ref{lem:eta-estimate}, Part~(ii) of Lemma~\ref{lem:preliminary-estimates} and \ref{lem:eta-estimate} ensure that the
nodal projection remains inactive. Because the compact set in Part~(ii) of Lemma~\ref{lem:preliminary-estimates} is chosen independently of $C_E$, all constants appearing below are also independent of $C_E$. In addition, these constants
are uniform in $n$, $N$, and $\Delta t$. Hence, by using,
\begin{align*}
\hat e_{N,U}^{n+1}
=
\tilde e_{N,U}^{n+1}-\eta_U^{n+1},
\qquad
\hat e_{N,V}^{n+1}
=
\tilde e_{N,V}^{n+1}-\eta_V^{n+1}.
\end{align*}
Young's inequality and Lemma~\ref{lem:eta-estimate}, we have, for a fixed constant $C_C>0$,
\begin{align}\label{correction-stability-estimate}
\mathcal E^{n+1}
\le
(1+C_C\Delta t)\widetilde{\mathcal E}^{n+1}
+
C_C\Delta t
\left(
\mathcal E^n+\mathcal E^{n-1}
+\Delta t^4+N^{-2l}
\right).
\end{align}
Combining this estimate with \eqref{predictor-estimate}, and taking
$\Delta t\le1$, gives
\begin{align}\label{error-recursion}
\mathcal E^{n+1}
\le
(1+C_R\Delta t)\mathcal E^n
+
C_R\Delta t\,\mathcal E^{n-1}
+
C_R\Delta t(\Delta t^2+N^{-l})^2,
\end{align}
where, for example, $C_R:=C_P+2C_C+C_PC_C.$
For later use, set $A_m:=\max_{0\le j\le m}\mathcal E^j.$
Whenever \eqref{error-recursion} holds through time level $m+1$,
$$A_{m+1}\le(1+2C_R\Delta t)A_m+
C_R\Delta t(\Delta t^2+N^{-l})^2 .$$
Iterating this inequality and using \eqref{initial-energy-bound} gives,
for $m\Delta t\le T$,
$$
A_m\le C_G(\Delta t^2+N^{-l})^2,
$$
where the fixed Gronwall constant may be taken as $C_G:=
e^{2C_RT}C_{\rm ini}
+
\frac12\left(e^{2C_RT}-1\right).$
We now fix
\begin{equation}\label{fixed-energy-barrier}
C_E:=2\max\{1,C_G\}.
\end{equation}

Let $\beta_0$ and $\Delta t_F$ be the constants in
Lemma~\ref{lem:eta-estimate}. Since $C_E$ is fixed, choose
$\Delta t_0>0$, $N_0\in\mathbb N$, and $c_0>0$ such that all preceding
projection and separation estimates hold,
$$
\Delta t_0\le\min\{1,\Delta t_F\},
\qquad
\Delta t_0^2+N_0^{-l}
\le
\frac{\beta_0}{2\sqrt{C_E}+1},
\qquad
c_0\le c_B(C_E),
$$
and $c_0$ is sufficiently small to close the $L^\infty$ bounds below.

We prove by induction that, through every constructed time level $n$,
\begin{equation}\label{energy-induction}
\max_{0\le j\le n}\mathcal E^j
\le
C_E(\Delta t^2+N^{-l})^2,
\end{equation}
the bootstrap condition \eqref{bootstrap-assumption} holds, and all
preceding corrections lie in $\mathcal I_0$ with inactive nodal
projections.

For $n=1$, \eqref{initial-energy-bound} and
\eqref{fixed-energy-barrier} give \eqref{energy-induction}.
The starting accuracy, \eqref{inverse-estimate}, and
$N^d(\Delta t^2+N^{-l})\le c_0$ give the first-line bounds in
\eqref{bootstrap-assumption}. Moreover,
\begin{align*}
\widehat e_{N,U}^{3/2}
=
\frac32\hat e_{N,U}^1-\frac12\hat e_{N,U}^0,
\qquad
\widehat e_{N,V}^{3/2}
=
\frac32\hat e_{N,V}^1-\frac12\hat e_{N,V}^0,
\end{align*}
so the same argument gives the initial extrapolated bounds.

Assume now that the induction properties hold through time level $n$.
Then
$$
\max\{\mathcal E^n,\mathcal E^{n-1}\}
\le C_E(\Delta t^2+N^{-l})^2,
$$
and hence Part~(ii) of Lemma~\ref{lem:preliminary-estimates} applies. Together with the
induction hypothesis on the preceding corrections,
part~(iii) of Lemma~\ref{lem:preliminary-estimates} and
\ref{lem:zero-shift-residual} are also applicable. Furthermore,
\begin{align*}
\beta_n
\le
(2\sqrt{C_E}+1)(\Delta t^2+N^{-l})
\le\beta_0.
\end{align*}
Lemma~\ref{lem:eta-estimate} therefore shows that the scalar equation at
step $n+1$ has a unique root
$\widehat\xi_N^{n+1}\in J_n\subset\mathcal I_0$.
The correction is inactive, and \eqref{error-recursion} holds at this
step.

Since \eqref{error-recursion} now holds at every constructed step up to
$n+1$, the above discrete Gronwall estimate gives
\begin{align}\label{strict-energy-closure}
\max_{0\le j\le n+1}\mathcal E^j
\le
C_G(\Delta t^2+N^{-l})^2
\le
\frac{C_E}{2}(\Delta t^2+N^{-l})^2 .
\end{align}
Thus the energy induction hypothesis is strictly proved.

By \eqref{strict-energy-closure} and \eqref{inverse-estimate},
\begin{align*}
\|U_N^{n+1}-\Pi_NU(t^{n+1})\|_{L^\infty}
+
\|V_N^{n+1}-\Pi_NV(t^{n+1})\|_{L^\infty}
\le
C\sqrt{C_G}\,
N^d(\Delta t^2+N^{-l}).
\end{align*}
Choosing $c_0$ sufficiently small closes the first line of
\eqref{bootstrap-assumption}. Since
\begin{align*}
\widehat e_{N,U}^{n+\frac32}
=
\frac32\hat e_{N,U}^{n+1}
-\frac12\hat e_{N,U}^{n},
\qquad
\widehat e_{N,V}^{n+\frac32}
=
\frac32\hat e_{N,V}^{n+1}
-\frac12\hat e_{N,V}^{n},
\end{align*}
we have 
\begin{align*}
\left\|\hat{e}_{N, U}^{n+\frac{3}{2}}\right\|_{L^{\infty}}+\left\|\hat{e}_{N, V}^{n+\frac{3}{2}}\right\|_{L^{\infty}}\leq C \sqrt{C_G} N^d(\Delta t^2+N^{-l}) .\end{align*}
Hence, for $n\le N_T-2$, the projected exact extrapolations and
the choice of sufficiently small $c_0$ imply the second line of
\eqref{bootstrap-assumption} at level $n+1$.
At the final step $n=N_T-1$, only the state bound at level $N_T$ is
needed; no further extrapolated state is required.

Consequently,
\begin{align*}
\max_{0\le n\le N_T}\mathcal E^n
\le
C_G(\Delta t^2+N^{-l})^2.
\end{align*}
Lemma~\ref{lem:eta-estimate} further gives
\begin{align*}
\max_{1\le n\le N_T-1}
\left(
|\eta_U^{n+1}|+|\eta_V^{n+1}|
\right)
\le
C\Delta t(\Delta t^2+N^{-l}).
\end{align*}
Finally,
\begin{align*}
U(t^n)-U_N^n
=
\bigl(U(t^n)-\Pi_NU(t^n)\bigr)
+\hat e_{N,U}^n,
\end{align*}
and the analogous identity holds for $V$. The projection estimates
\eqref{project-operator-error}--\eqref{project-operator-discrete-error}
and \eqref{disc-inner-product} give the asserted error bounds.
\end{proof}


\section{Numerical Results}
We first verify temporal accuracy and then examine the constructed schemes in
$\varepsilon$- and $\tau$-dependent multiscale regimes, including
spatial localization, fast--slow relaxation, the quasi-steady limit,
pulse splitting, and long-time robustness. Unless otherwise specified,
$p=q=2$, $r=s=3$ $\alpha_2=0$,
$S_U=S_V=2$, $a=10^{-10}$.

\subsection{Convergence test}

We first verify the temporal accuracy of Schemes~II and IV and compare
them with BDF2 using the same spectral spatial discretization.

\begin{figure}[!htb]
	\centering
\subfigure{
	\includegraphics[width=3.6cm]{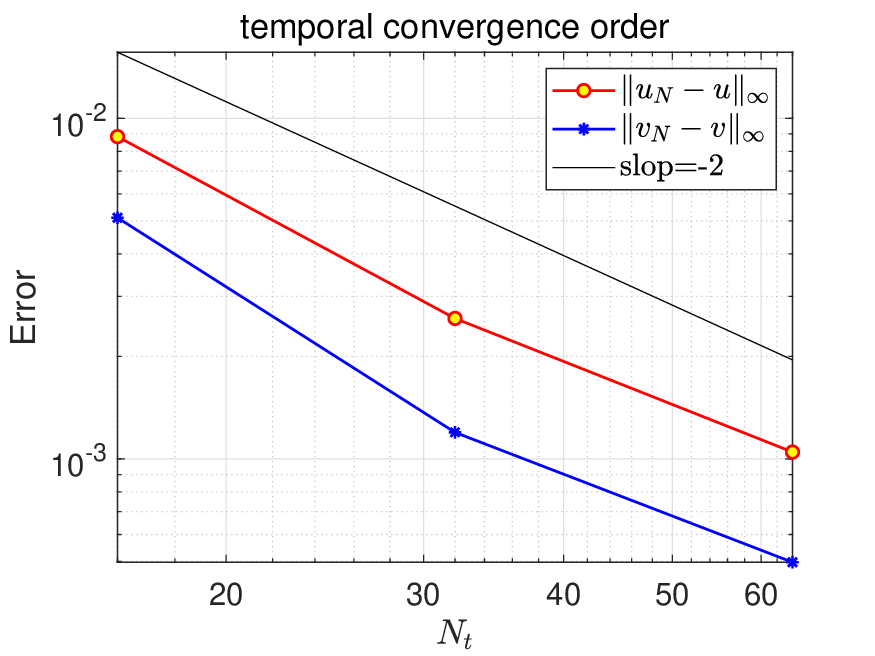}}
	\subfigure{
	\includegraphics[width=3.6cm]{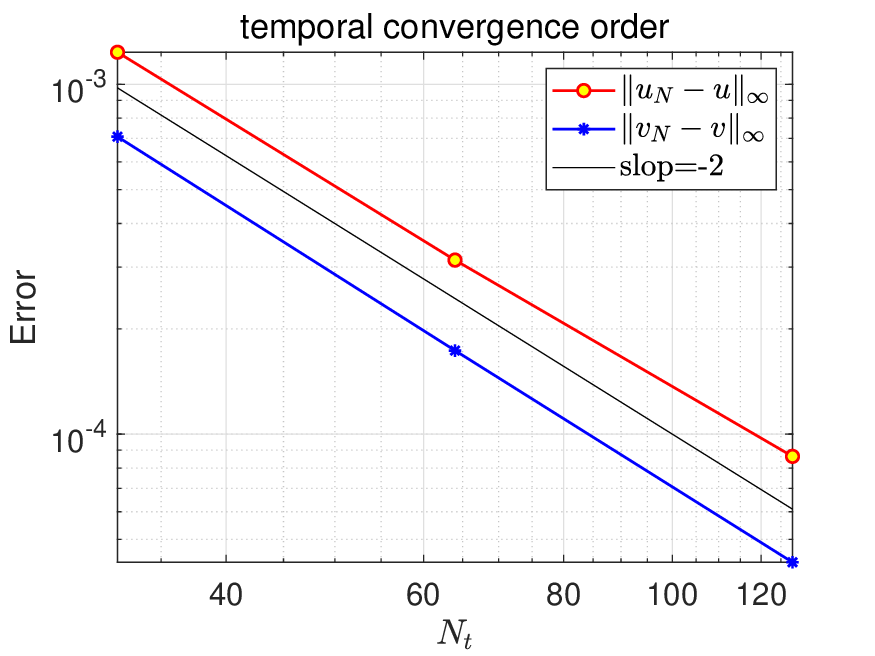}}
	\subfigure{
	\includegraphics[width=3.6cm]{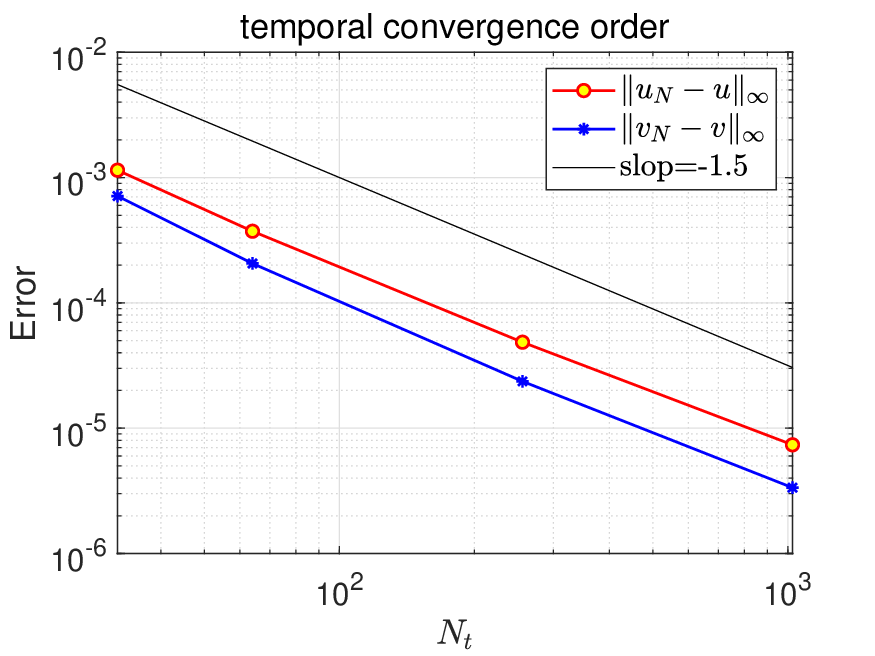}}
\vspace{-3mm}
   \caption{$L^\infty$ temporal errors for Scheme~IV (left),
Scheme~II (middle), and BDF2 (right) for \eqref{initial_cond1}
with $N=64$.}
   \label{fig:LG-BDF2-time1}
\end{figure}
\begin{figure}[!htb]
	\centering
    \subfigure{
	\includegraphics[width=3.6cm]{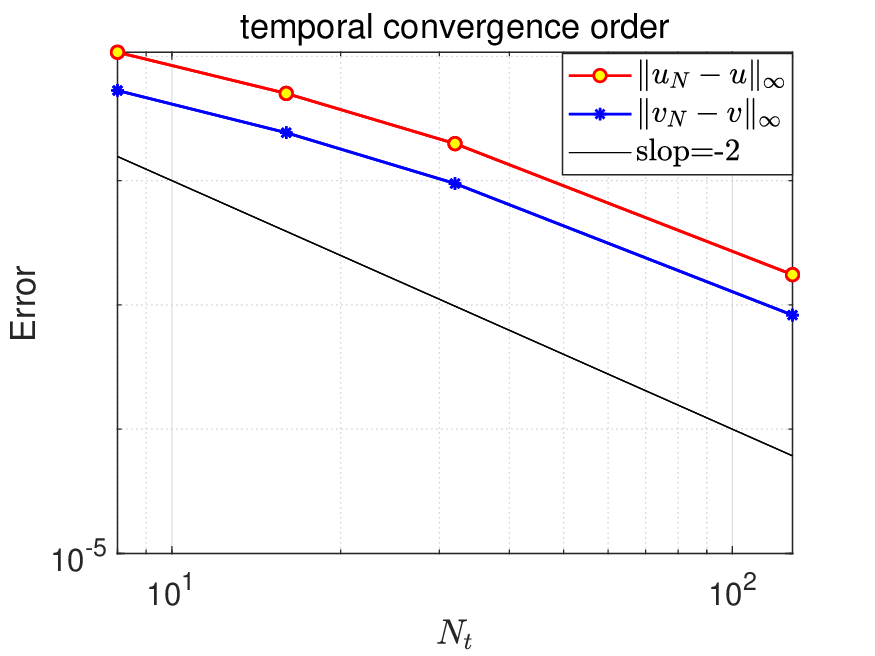}}
	\subfigure{
	\includegraphics[width=3.3cm]{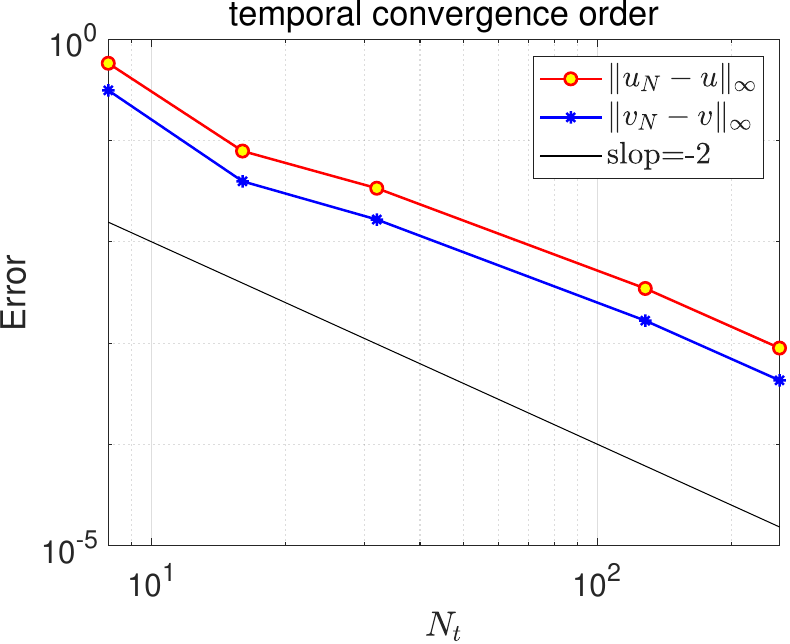}}
	\subfigure{
	\includegraphics[width=3.3cm]{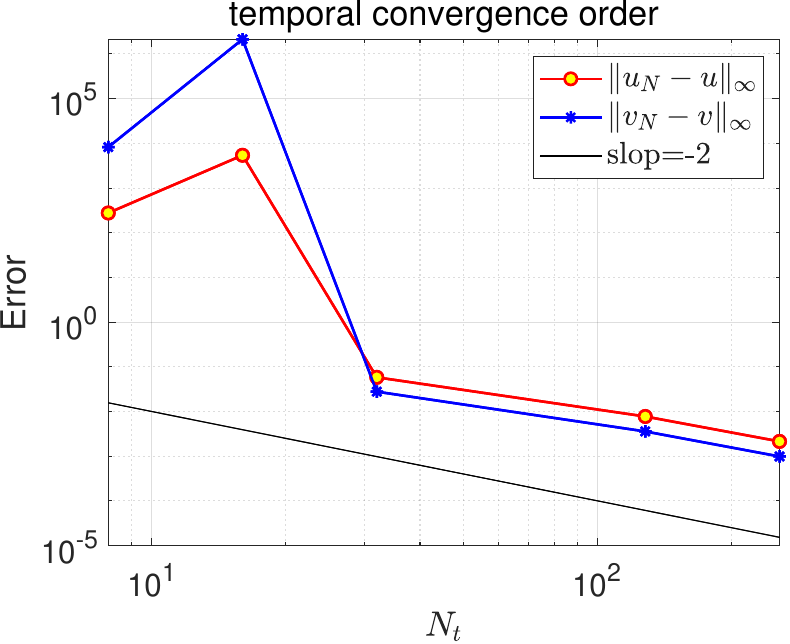}}
\vspace{-3mm}
  \caption{$L^\infty$ temporal errors for the bound-preserving
Scheme~IV (left), bound-preserving Scheme~II (middle), and BDF2
(right) for \eqref{initial_cond2} with $N=32$.}
   \label{fig:LG-BDF2-bound-preserve-time2}
\end{figure}

\begin{example}\label{example1}
Let $D_1=0.04^2,\ D_2=8D_1,\ \tau=1,\ T=1,\ \alpha_2=0$. We consider the following initial conditions to the GM system \eqref{General Neumann GM system}-\eqref{fguv} on the square domain $\Omega=(-1,1)^2$:
\begin{align}\label{initial_cond1}
&U_0(x,y)=\text{sech}^2\Big(\frac{\sqrt{x^2+y^2}}{2\sqrt{D_1}}\Big),\quad
V_0(x,y)=\text{sech}^2\Big(\frac{\sqrt{x^2+y^2}}{2\sqrt{D_1}}\Big)+0.1,\\
\label{initial_cond2}
&U_0(x,y)=\sin\Big(\frac{\pi}{2}x\Big)\sin\Big(\pi y\Big)+1.01,\quad V_0(x,y)=\cos\Big(\frac{\pi}{2}x\Big)\cos\Big(\pi y\Big)+1.01.
\end{align}
\end{example}
For the first initial condition \eqref{initial_cond1}, we compare Scheme~IV and Scheme~II without activating the bound-preserving projection, with the standard BDF2 method, using the numerical solution computed with
$\Delta t=2^{-14}$ as the reference. Figure~\ref{fig:LG-BDF2-time1} shows that both proposed schemes achieve the expected second-order temporal convergence, whereas the observed convergence rate of BDF2 is approximately $3/2$ for this test problem. For the second initial condition \eqref{initial_cond2}, we compare the bound-preserving versions of Schemes~II and~IV with the standard BDF2
method. This test is designed to investigate the behavior of the methods under relatively large time steps. Figure~\ref{fig:LG-BDF2-bound-preserve-time2}
shows that the proposed schemes remain robust for larger values of $\Delta t$, whereas the performance of BDF2 deteriorates under the same temporal resolutions.

\vspace{-0.7cm}


\subsection{Multiscale validation}\label{subsec:multiscale-validation}
We next test Scheme~IV under increasingly strong spatial and temporal scale separation. Along with the solution profiles, we record the nodal lower bounds, the pseudo-energy residual $\mathcal R_E^{n+1}$, and the iteration
counts associated with the scalar correction. These numerical simulations are used to assess the robustness and resolving capability of the constructed scheme in
multiscale regimes. We do not claim asymptotic-preserving or uniformly accurate properties in these tests.
\begin{equation}\label{eq:multiscale-energy-residual}
\mathcal R_E^{n+1}
:=E_N^{n+1}-E_N^n
-\Delta t\left(
-\frac1r\|\mu^{n+\frac12}\|_N^2
+\frac1{q\tau}\|\nu^{n+\frac12}\|_N^2
\right),
\end{equation}
which should vanish up to the scalar-solver tolerance by \eqref{dis-energy-2-order}.  
\subsubsection{$\varepsilon$-dependent spatial scales: $D_2=O(1)$}

\begin{example}\label{ex:mms-spatial}
We consider the strongly separated diffusion scales $D_1=\varepsilon^2$, $D_2=0.5$, on $\Omega=(-1,1)^2$, with $\tau=2$ and $S_U=S_V=2$. The initial data are
$$
U_0(x,y)=\frac12\operatorname{sech}^2\!\left(
\frac{\sqrt{x^2+y^2}}{2\varepsilon}\right),
\qquad
V_0(x,y)=\frac{\cosh(1-\sqrt{x^2+y^2})}{3\cosh 1}.
$$
We take $\Delta t=10^{-3}$, $T=0.2$, and $$\varepsilon=0.08,\ 0.05,\ 0.032,\ 0.02.$$
For these four cases, the spatial resolutions are $$(48,64,80),\ (64,88,112),\ (96,128,160),\ (128,160,192),$$
respectively, with three successive resolutions used for a
spatial-refinement check. As $\varepsilon$ decreases, the diffusion
contrast $D_2/D_1$ increases from $78.125$ to $1250$.
\end{example}

\begin{figure}[ht!]
\centering
\includegraphics[
    width=0.92\textwidth,
]{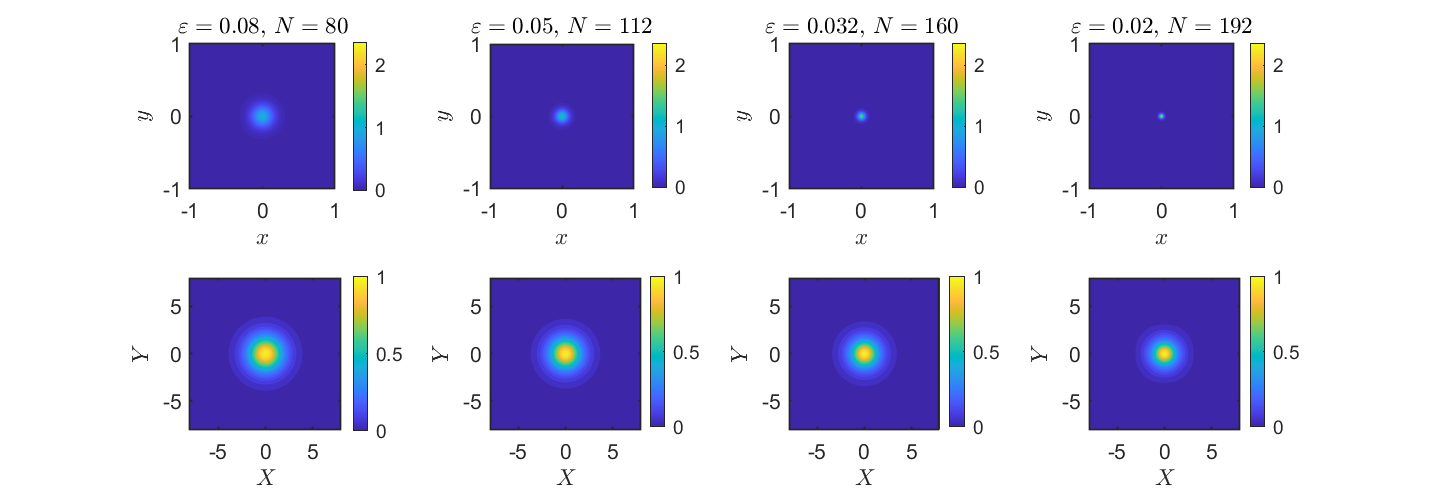}
\vspace{-3mm}
\caption{Spatial localization for Scheme~IV with
$D_1=\varepsilon^2$ and $D_2=0.5$.
Top: finest-grid activator fields at $T=0.2$.
Bottom: corresponding views in the rescaled inner coordinates
defined by \eqref{eq:mms-inner-coordinate}.}
\label{fig:mms1-fields}
\end{figure}

\begin{figure}[ht!]
\centering
\includegraphics[
    width=0.92\textwidth,
    trim=0 11.1cm 0 11.2cm,
    clip
]{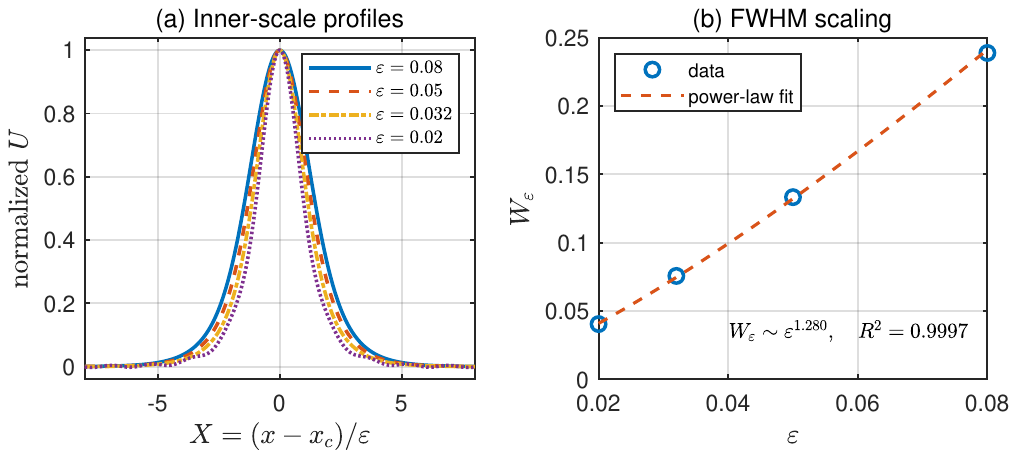}
\vspace{-3mm}
\caption{Inner-scale profiles and quantitative localization in the
$\varepsilon$-dependent spatial-scale test.
(a) Normalized one-dimensional activator profiles in the inner
coordinate $X=(x-x_c)/\varepsilon$.
(b) Measured FWHM $W_\varepsilon$ and the corresponding power-law fit.}
\label{fig:mms1-scaling}
\end{figure}

Figure~\ref{fig:mms1-fields} displays the finest-grid activator fields.
To examine the localized structures on the inner spatial scale, we use
\begin{equation}\label{eq:mms-inner-coordinate}
X=\frac{x-x_c}{\varepsilon},\qquad
Y=\frac{y-y_c}{\varepsilon},
\end{equation}
where $(x_c,y_c)$ denotes the center of dominant spike. Figure~\ref{fig:mms1-scaling}(a) compares amplitude-normalized
one-dimensional sections through the dominant spike in the stretched
coordinate $X$,
$$
\widetilde U_\varepsilon(X)
=
\frac{U(x_c+\varepsilon X,y_c,T)-U_{\rm bg}}
     {U_{\rm peak}-U_{\rm bg}}.
$$ The physical-space solutions become increasingly localized as $\varepsilon$ decreases, while the corresponding rescaled
inner-coordinate views retain a comparable localized structure.

To characterize the physical width of the localized structure, let
$W_\varepsilon$ denote the full width at half maximum (FWHM) of the
same one-dimensional section.  Panel~(b) shows that $W_\varepsilon$
decreases systematically with $\varepsilon$.  The four finest-grid
measurements give the descriptive power-law fit
\begin{align*}
W_\varepsilon\sim \varepsilon^{1.280},
\qquad R^2=0.9997.
\end{align*}
This fit is used only as a finite-parameter scaling diagnostic and
is not claimed to represent an asymptotic scaling law.

The relative change in the FWHM between the medium and finest resolutions remains below $2.3\times10^{-3}$ for all four values of $\varepsilon$. Despite the increasing scale separation, Scheme~IV remains robust throughout the computations. The activator remains nonnegative up to
roundoff, the inhibitor stays uniformly positive ($\min V_N\approx0.199$), the maximum pseudo-energy residual is below $10^{-9}$, and the safeguarded scalar correction requires at most nine
iterations. Hence the structure-preserving mechanism remains effective as the diffusion contrast increases to $D_2/D_1=1250$.

\subsubsection{$\tau$-dependent fast initial layer}

\begin{figure}[ht!]
\centering
\includegraphics[
    width=0.92\textwidth,
    trim=0 11.3cm 0 11.3cm,
    clip
]{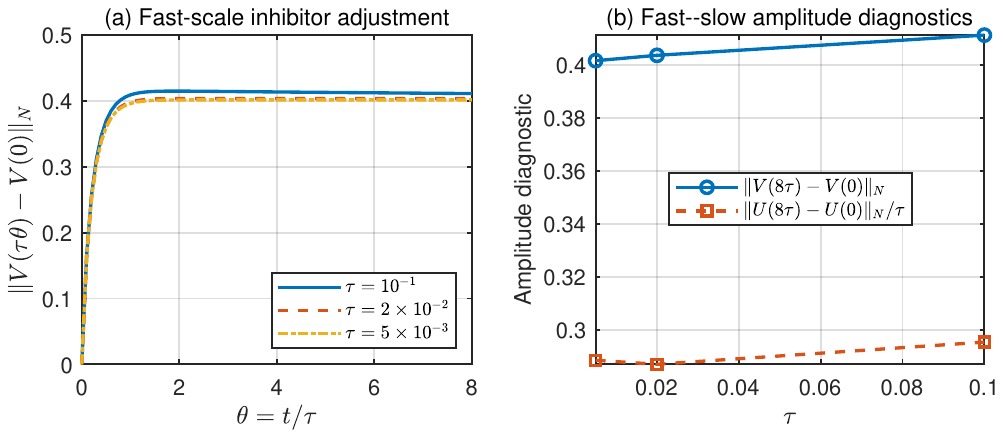}
\vspace{-3mm}
\caption{
Fast-scale diagnostics for Scheme IV:
(a) inhibitor adjustment $D_V(\theta;\tau)$;
(b) $\|V(8\tau)-V(0)\|_N$ and
$\|U(8\tau)-U(0)\|_N/\tau$ versus $\tau$.
}
\label{fig:mms2-fast-layer}
\end{figure}

\begin{example}\label{ex:mms-fast-layer}
We first examine the fast temporal scale generated by $\tau\ll1$.
On $\Omega=(-1,1)^2$, we take $D_1=0.04^2,\ D_2=0.5,\ S_U=S_V=2,$
with the off-manifold initial data
\begin{align*}
U_0(x,y)=1+0.05\cos(\pi x)\cos(\pi y),
\qquad
V_0(x,y)=0.80+0.03\cos(\pi x)\cos(\pi y).
\end{align*}
We use $N=36$ and $\tau=10^{-1},\ 2\times10^{-2},\ 5\times10^{-3},\ \Delta t=\frac{\tau}{200},\ T=8\tau $.
\end{example}
Introducing the fast time $\theta=\frac{t}{\tau},$
we monitor the unnormalized inhibitor adjustment
\begin{equation}\label{eq:mms-fast-adjustment}
D_V(\theta;\tau)
=
\|V(\tau\theta)-V(0)\|_N,
\qquad 0\le\theta\le8.
\end{equation}
As shown in Figure~\ref{fig:mms2-fast-layer}(a), the inhibitor
adjustment occurs on the fast scale $\theta=O(1)$ for all three
values of $\tau$. Moreover,
\begin{align*}
&\|V(8\tau)-V(0)\|_N
=
0.411,\ 0.404,\ 0.402,\quad\frac{\|U(8\tau)-U(0)\|_N}{\tau}
=
0.295,\ 0.287,\ 0.289
\end{align*}
for decreasing $\tau$, respectively. Thus the computations are
consistent with an $O(1)$ inhibitor adjustment, while the activator changes only by $O(\tau)$
over the same interval.

\subsubsection{ Asymptotic behavior as $\tau\to0$}
\begin{example}\label{ex:mms-reduced-limit}
We next examine the asymptotic limit $\tau\to0$, in which the full
parabolic--parabolic GM system degenerates to a parabolic--elliptic
limit system. Well-prepared initial data are used to suppress the
fast initial layer.  Let
\begin{align*}
D_1=0.04^2,\qquad D_2=0.5,\qquad
U_0(x,y)=1+0.05\cos(\pi x)\cos(\pi y),
\end{align*}
and determine $V_0$ from the quasi-steady constraint
\begin{align*}
D_2\Delta V_0+g(U_0,V_0)=0.
\end{align*}
The full GM system is solved with $N=40$, $\Delta t=10^{-4}$,
$T=0.05$, and  $\tau=0.08,\ 0.04,\ 0.02,\ 0.01,\ 0.005$.
For comparison, the degenerate limit system
\begin{equation}\label{eq:mms-reduced-system}
U_t=D_1\Delta U+f(U,V),
\qquad
0=D_2\Delta V+g(U,V)
\end{equation}
is solved with time step $5\times10^{-5}$.
\end{example}

Let $(U_\tau,V_\tau)$ and $(U_{\rm deg},V_{\rm deg})$ denote the
solutions of the full and degenerate limit systems at $T$,
respectively.
\begin{equation}\label{eq:mms-full-reduced-errors}
E_U(\tau)
=
\frac{\|U_\tau-U_{\rm deg}\|_N}
     {\|U_{\rm deg}\|_N},
\qquad
E_V(\tau)
=
\frac{\|V_\tau-V_{\rm deg}\|_N}
     {\|V_{\rm deg}\|_N},
\end{equation}
and define the combined relative error $E(\tau)$ analogously.

\begin{figure}[ht!]
\centering
\includegraphics[
    width=0.92\textwidth,trim=0 11.25cm 0 11.5cm,
    clip 
]{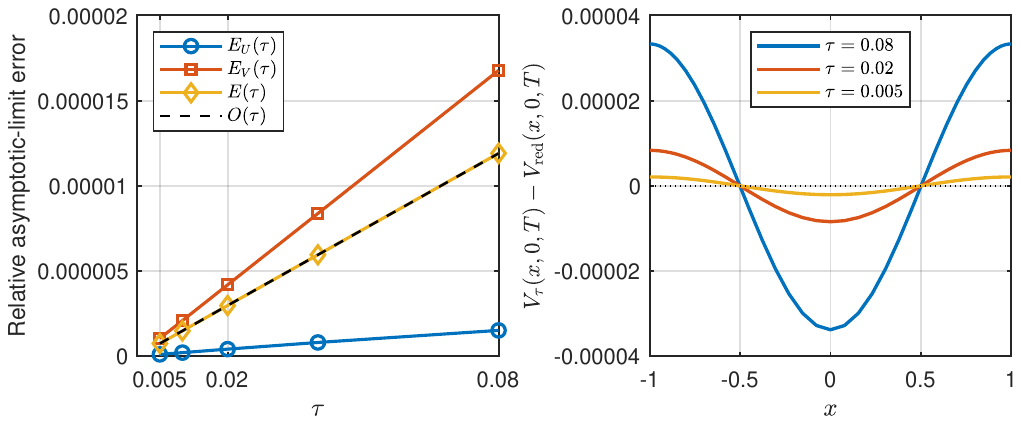}
\vspace{-3mm}
\caption{
Validation of the $\tau\to0$ limit:
(a) relative errors $E_U(\tau)$, $E_V(\tau)$, and $E(\tau)$
with an $O(\tau)$ reference;
(b) final-time inhibitor differences
$V_\tau(x,0,T)-V_{\rm deg}(x,0,T)$.
}
\label{fig:mms2-limit}
\end{figure}

Figure~\ref{fig:mms2-limit} gives two complementary views of the
degenerate limit. Panel~(a) shows $E_U(\tau)$, $E_V(\tau)$,
and $E(\tau)$ together with the first-order reference behavior.
Panel~(b) displays the final-time inhibitor differences
\begin{align*}
V_\tau(x,0,T)-V_{\rm deg}(x,0,T)
\end{align*}
for representative values of $\tau$. The decreasing difference
profiles provide a solution-level view of the approach to the
quasi-steady degenerate model.

%
%
%
%
The errors decay linearly with $\tau$ and a least-squares fit gives $$E(\tau)\sim\tau^{1.000238},\qquad R^2=1.0000,$$ This first-order behavior is consistent with the quasi-steady reduction: setting $\tau=0$ removes the term $\tau V_t$ from the
full system, so the leading discrepancy between the full and limiting solutions is expected to be of order $\tau$.

For the reduced elliptic solve, the maximum discrete residual
is below $1.4\times10^{-10}$. In the full computations,
$\min U_N\ge 0.9486$, $\min V_N\ge0.9892$, and the maximum
pseudo-energy residual is below $1.8\times10^{-11}$.
Thus the computations are numerically consistent with the
quasi-steady limit while preserving the discrete constraints and
pseudo-energy identity.  

\subsection{Pattern dynamics and long-time robustness}
We next test Scheme~IV in nonlinear pattern-forming regimes under
$D_2=D_0\varepsilon^2$, followed by a long-time comparison with standard BDF2 approach.
\subsubsection{Pulse splitting in the $D_2/D_1=O(1)$ regime}
Pulse splitting refers to the evolution of a localized activator spike
into multiple peaks.  We consider
$D_1=\varepsilon^2,\ 
D_2=D_0\varepsilon^2,$
so that $D_2/D_1=D_0=O(1)$.  This scaling is complementary to
Example~\ref{ex:mms-spatial}, where $D_2=O(1)$ and hence
$D_2/D_1=O(\varepsilon^{-2})$.

\begin{example}\label{ex:pulse-splitting}
We use the perturbed one-spike initial data
\begin{equation}\label{eq:pulse-initial-data}
U_0(x,y)
=
\frac12\left(1+0.001\,C(y)\right)
\operatorname{sech}^2\!\left(
\frac{\sqrt{x^2+y^2}}{2\varepsilon}
\right),
\quad
V_0(x,y)
=
\frac{\cosh(1-\sqrt{x^2+y^2})}{3\cosh 1},
\end{equation}
where $C(y)=\sum_{i=1}^{20}\cos\left(\frac{\pi i}{2}y\right).$
Three parameter sets are considered:
$$
\begin{array}{c|cccc}
\text{Case}
& \varepsilon & \tau & D_0 & N \\ \hline
\mathrm{I}   & 0.04  & 2   & 8.5 & 40 \\
\mathrm{II}  & 0.04  & 1.5 & 7   & 48 \\
\mathrm{III} & 0.095 & 1   & 8   & 48
\end{array}
$$
with $D_2=D_0\varepsilon^2$ and
$\Delta t=2\times10^{-3}$ in all three cases.
\end{example}
    \begin{figure}[ht!]
\centering
\subfigure[{\scriptsize $T=1$}]{
    \includegraphics[width=2.8cm]{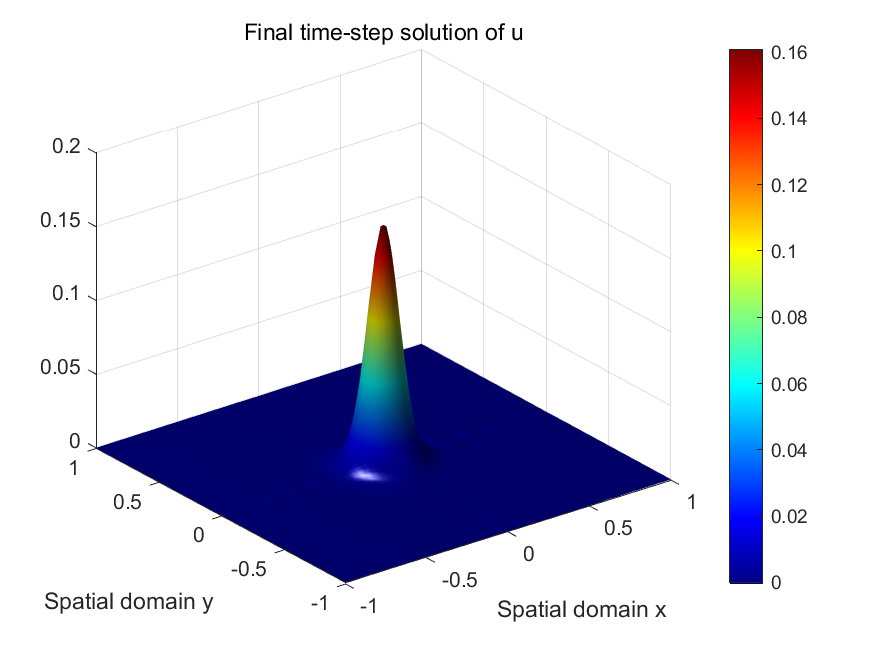}}
\subfigure[{\scriptsize $T=7$}]{
    \includegraphics[width=2.8cm]{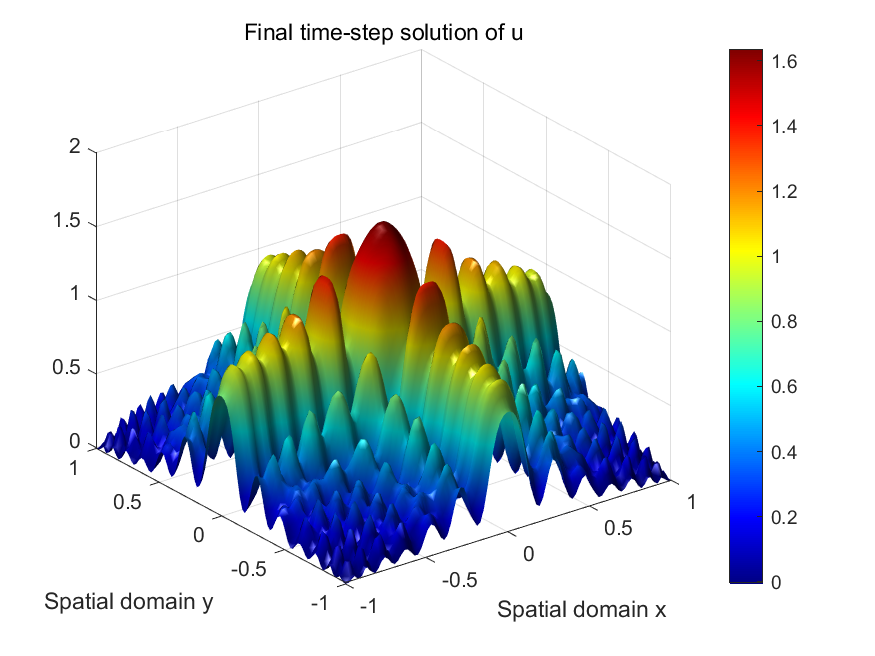}}
\subfigure[{\scriptsize $T=10$}]{
    \includegraphics[width=2.8cm]{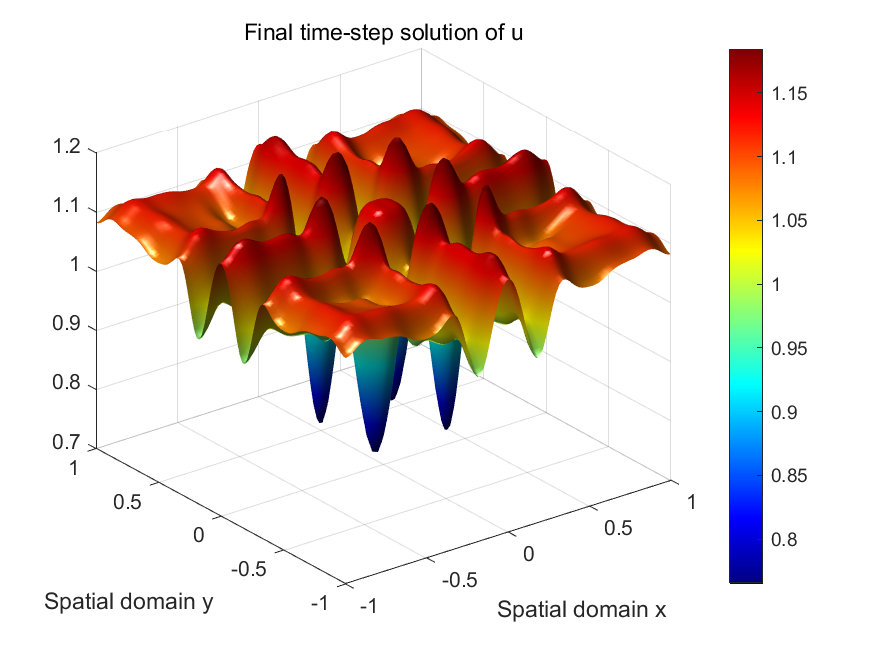}}
\subfigure[{\scriptsize $T=50$}]{
    \includegraphics[width=2.8cm]{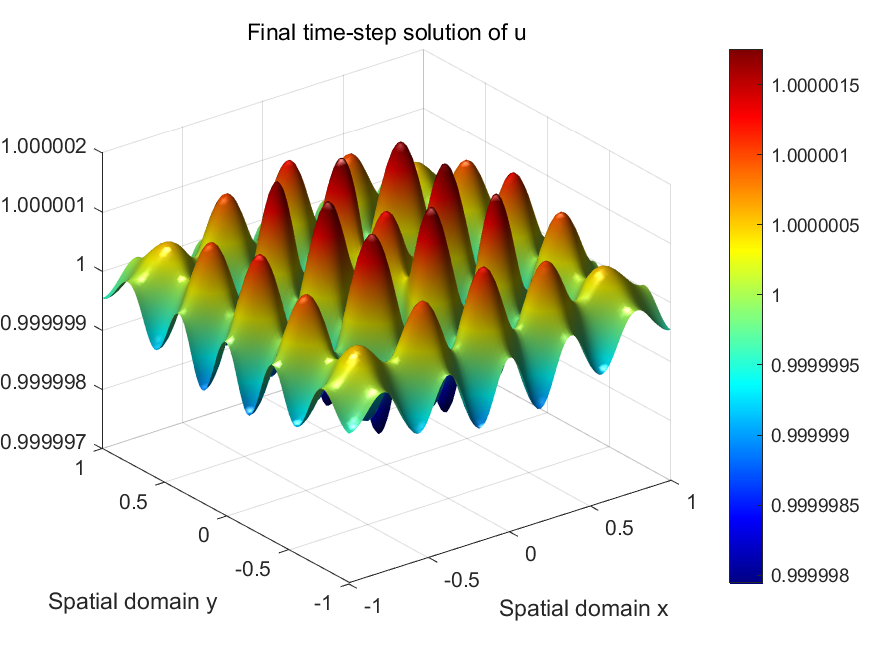}}
    \vspace{-1.5mm}
\subfigure[{\scriptsize $T=5$}]{
    \includegraphics[width=2.8cm]{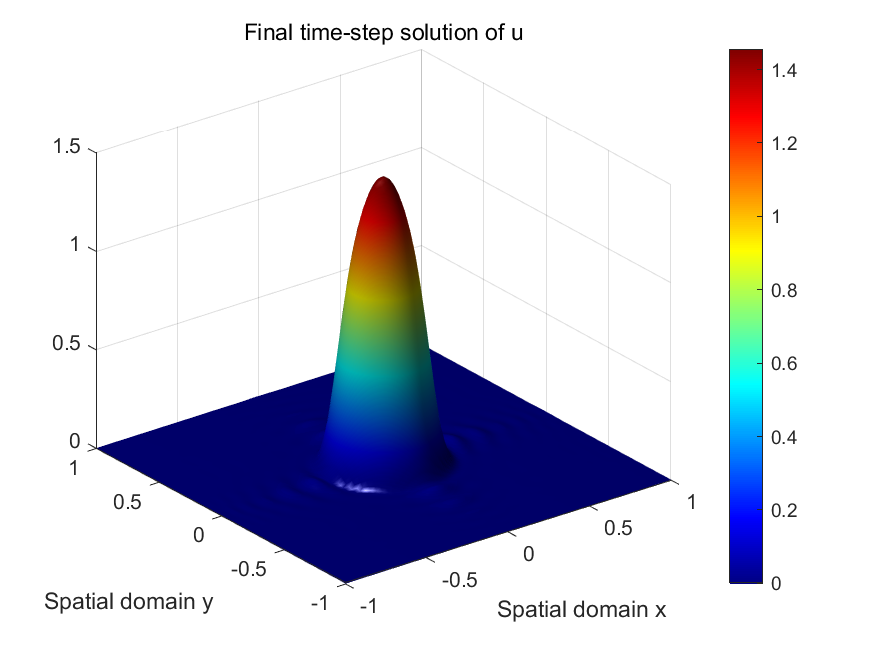}}
\subfigure[{\scriptsize $T=20$}]{
    \includegraphics[width=2.8cm]{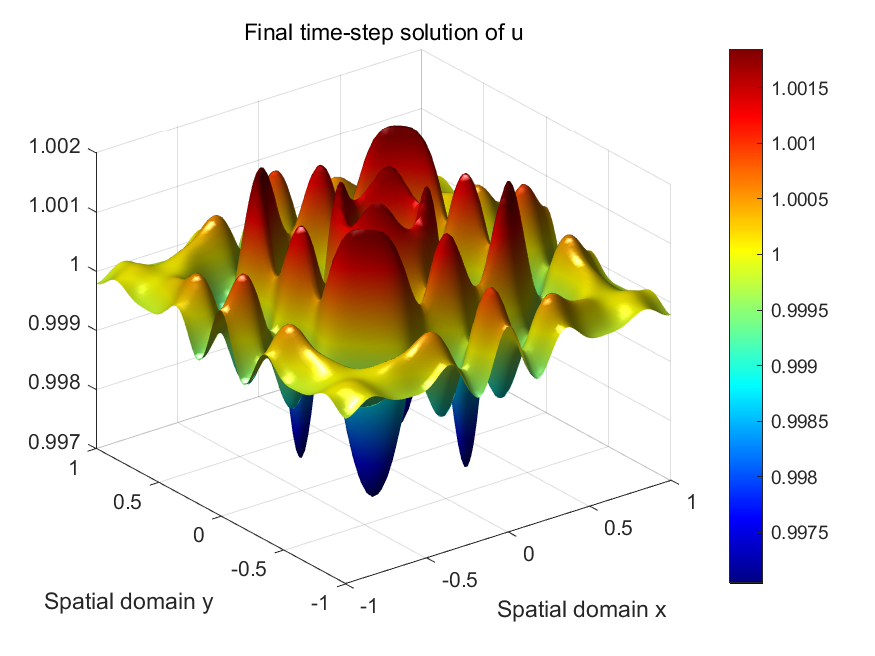}}
\subfigure[{\scriptsize $T=50$}]{
    \includegraphics[width=2.8cm]{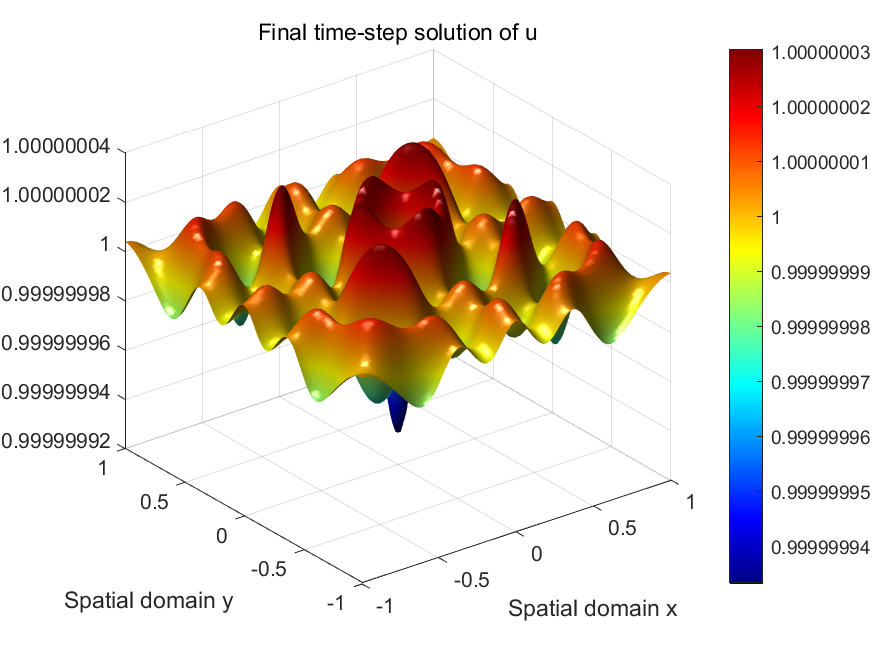}}
\subfigure[{\scriptsize Top view at $T=50$}]{
    \includegraphics[width=2.8cm]{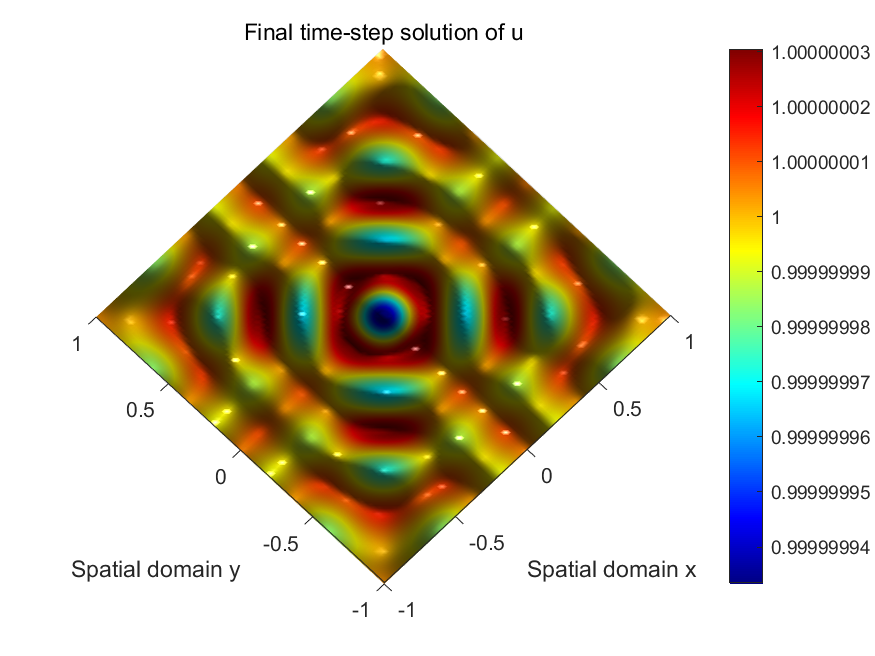}}
    \vspace{-3mm}
\subfigure[{\scriptsize $T=1$}]{
    \includegraphics[width=2.8cm]{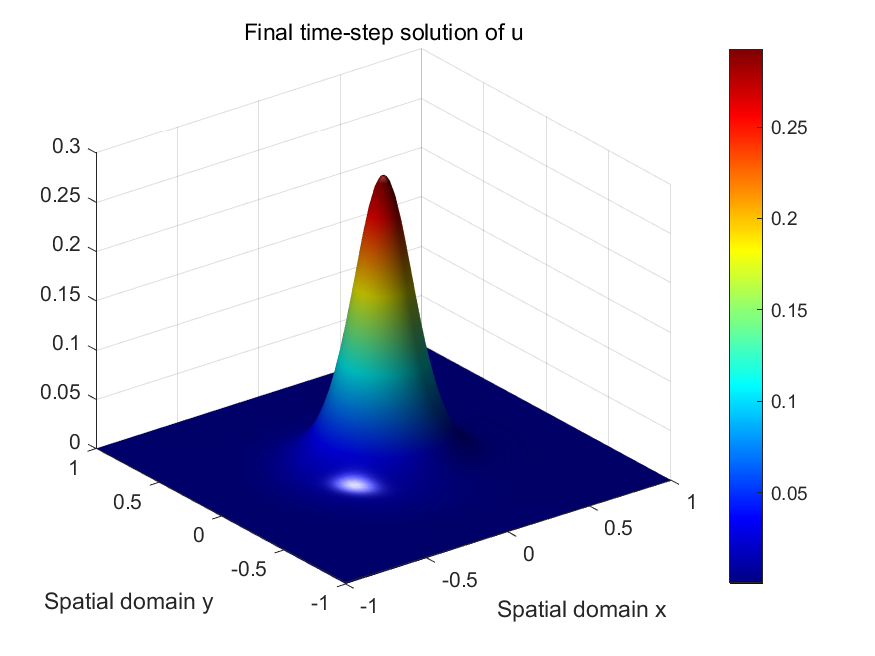}}
\subfigure[{\scriptsize $T=20$}]{
    \includegraphics[width=2.7cm]{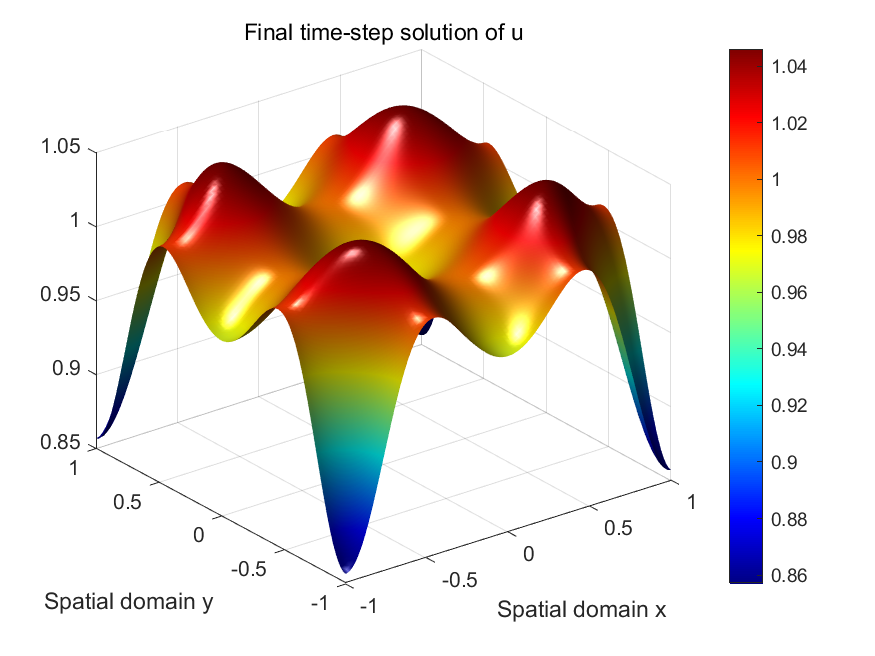}}
\subfigure[{\scriptsize $T=60$}]{
    \includegraphics[width=2.7cm]{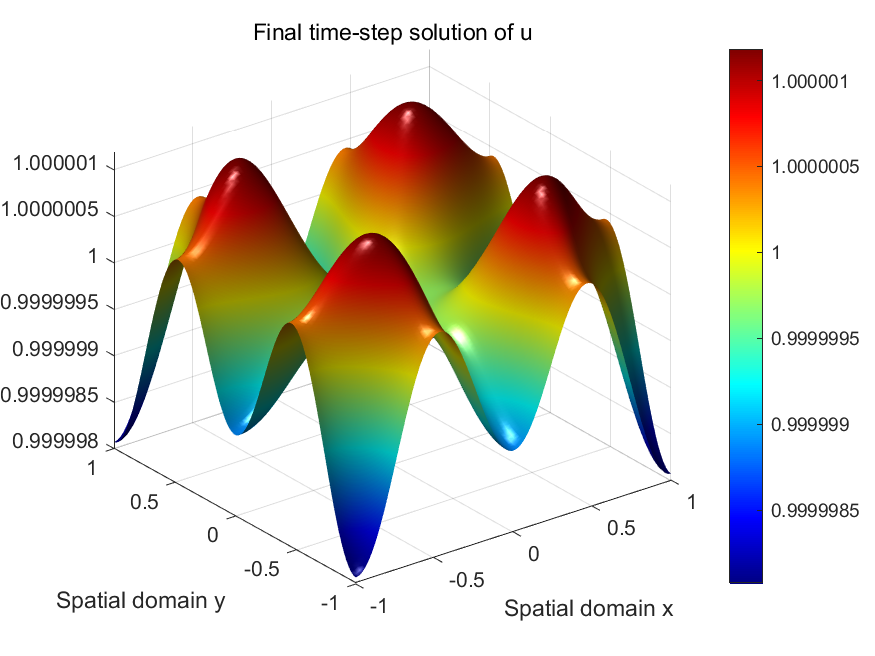}}
\subfigure[{\scriptsize Top view at $T=60$}]{
    \includegraphics[width=2.7cm]{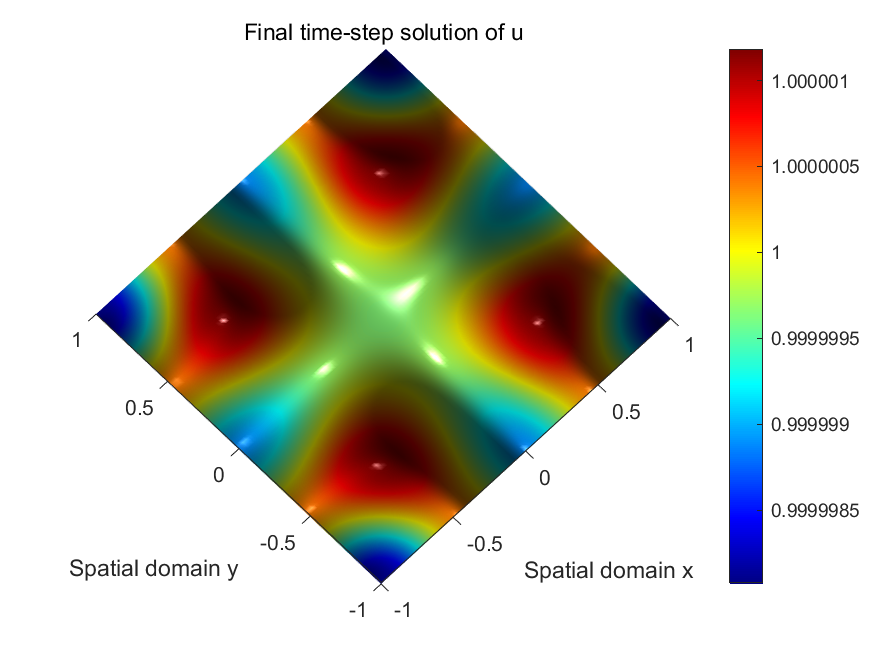}}
\caption{Pulse-splitting dynamics for the three parameter sets in
Example~\ref{ex:pulse-splitting}. Top: Case~I; middle: Case~II; bottom: Case~III.}
\label{fig:pulse-case3}
\end{figure}
Figure \ref{fig:pulse-case3}(a)-(l) shows three
distinct pulse-splitting scenarios in the regime
$D_2/D_1=O(1)$.  Scheme~IV follows substantial changes of the
localized morphology over long time intervals while maintaining the
prescribed lower bounds.  In Case~III, for example, the initial spike
first develops an approximately square-shaped profile and subsequently
splits along its edges into several symmetrically arranged peaks.

These qualitative behaviors are consistent with previously reported
GM pulse-splitting computations: Case~III is comparable with
Figure~10 of \cite{qiao2008numerical}, while Case~I agrees
qualitatively with \cite{fernandes2012adi}.  Together, the three cases
demonstrate the applicability of Scheme~IV to nonlinear localized
dynamics under the coupled-diffusion scaling
$D_1,D_2=O(\varepsilon^2)$.
\subsubsection{Long-time robustness: Scheme IV versus BDF2}
\begin{example}\label{ex:long-time-comparison}
We take $\varepsilon=0.05$, $\tau=0.15$, and $D_2=8.5\varepsilon^2$.  Scheme~IV and BDF2 are initialized with \eqref{eq:pulse-initial-data} and use the same
spatial discretization with $N=48$ and $\Delta t=10^{-3}$.  The solutions are compared up to $T=100$.
\end{example}
\begin{figure}[ht!]
\begin{center}
\subfigure{\includegraphics[width=3.2cm]{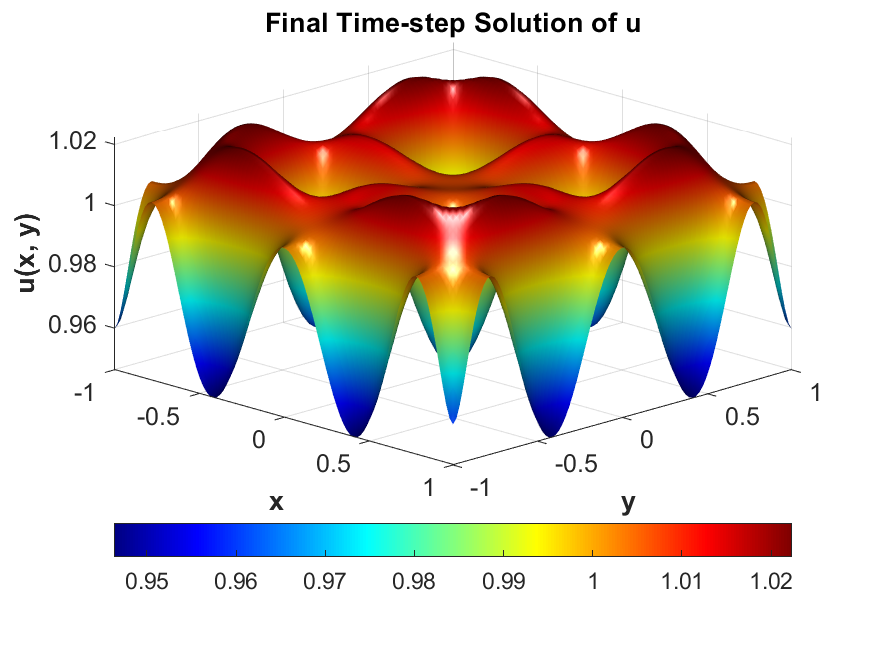}}
\subfigure{\includegraphics[width=3.2cm]{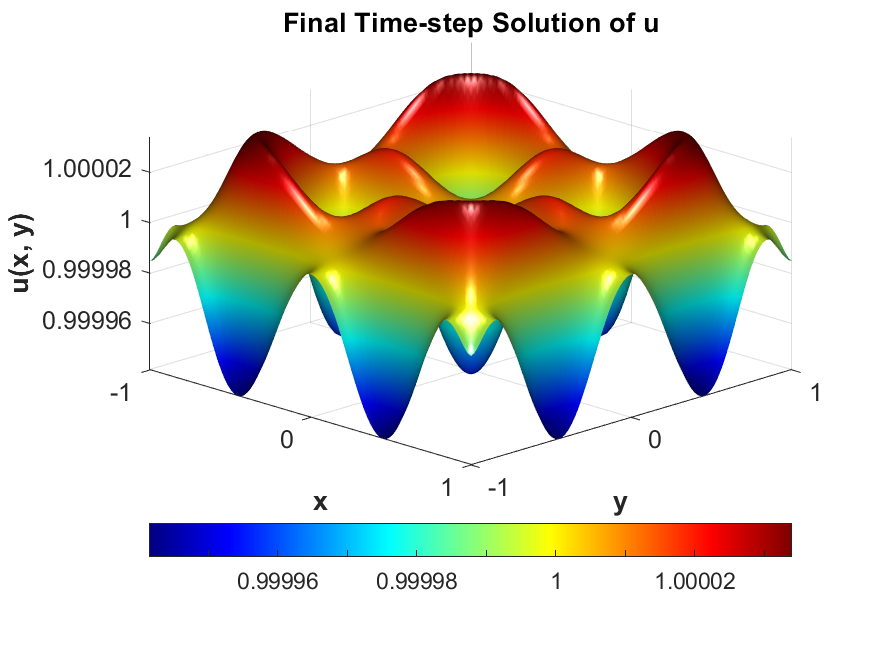}}
\subfigure{\includegraphics[width=3.2cm]{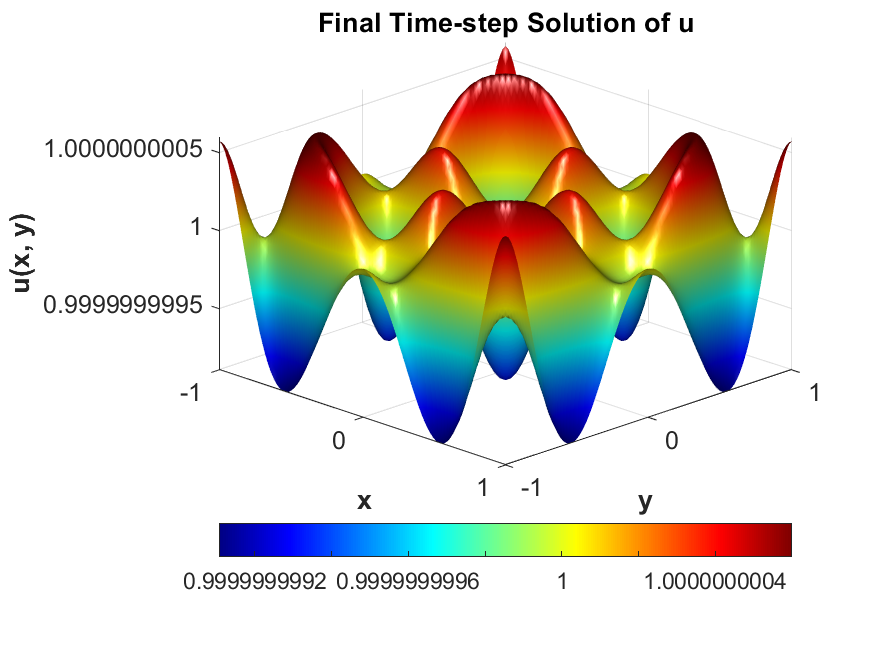}}
\vspace{-4.5mm}
\subfigure{\includegraphics[width=3.2cm]{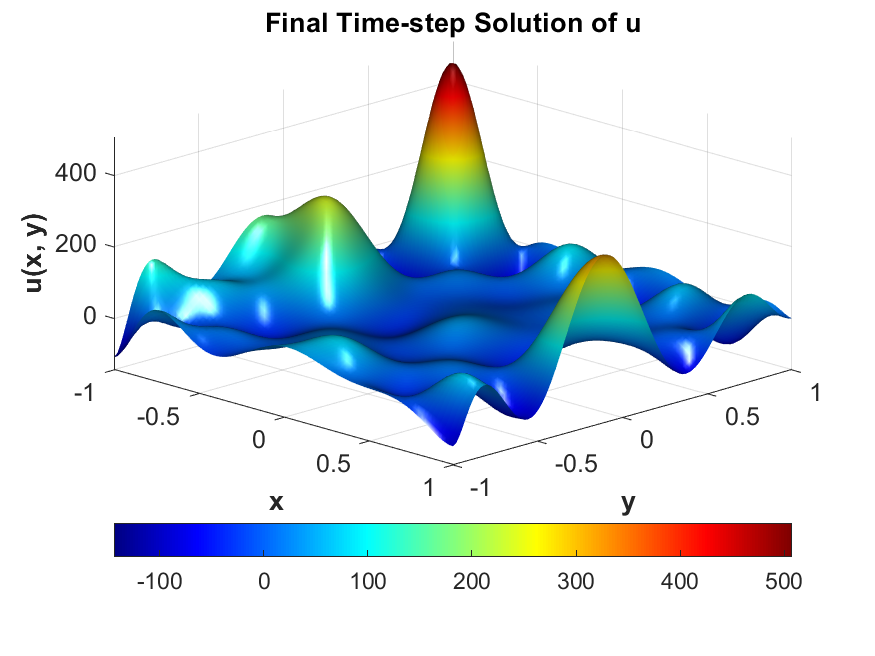}}
\subfigure{\includegraphics[width=3.2cm]{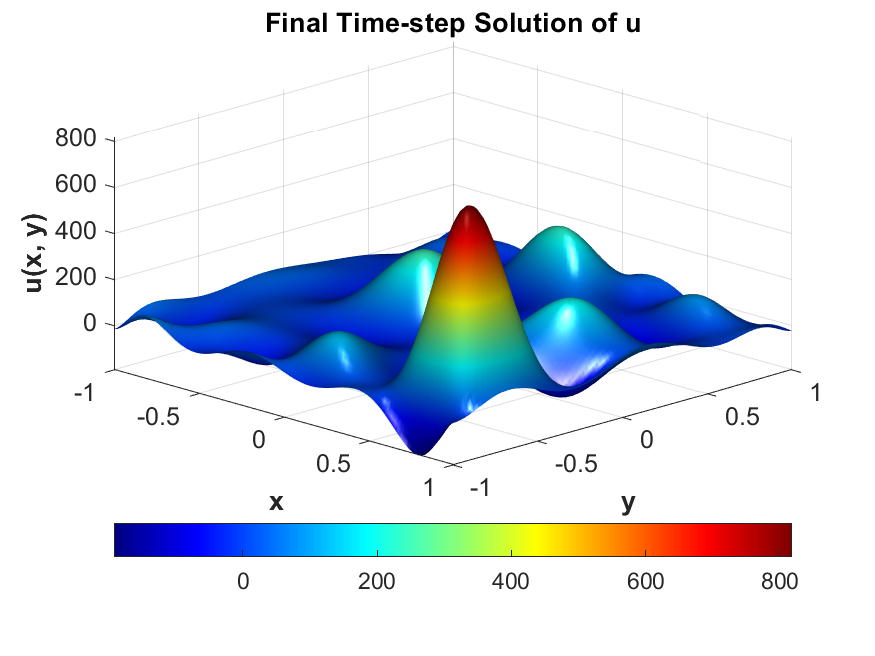}}
\subfigure{\includegraphics[width=3.2cm]{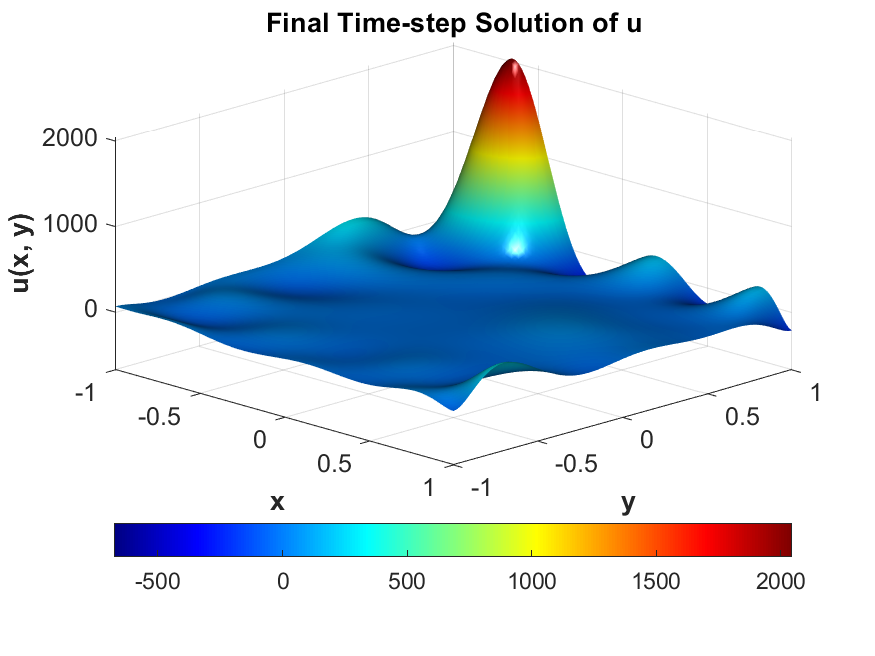}}
\caption{Long-time solutions of $U$ computed by Scheme~IV (top row) and the standard BDF2 scheme (bottom row) at $T=20$ (left), $T=50$ (middle), and $T=100$ (right).  The parameters are $p=q=2$, $r=s=3$, $N=48$, $\Delta t=10^{-3}$, $\varepsilon=0.05$, $\tau=0.15$, and $D_2=8.5\varepsilon^2$.}
\label{fig:long-time-comparison}
\end{center}
\end{figure}

Scheme~IV remains bounded and approaches the homogeneous state without
visible spurious oscillations, whereas BDF2 develops persistent
undershoots and overshoots under the same discretization parameters.
This comparison is intended as a long-time stress test rather than a
general ranking of the two methods.

\section{Conclusion Remarks}
We developed bound-preserving and pseudo-energy-law-preserving schemes for the Gierer--Meinhardt system under
$p+1=r$ and $q+1=s$ in this work.  The proposed Lagrange-multiplier formulation requires only linear elliptic solves and a scalar correction at each
time step.  For the second-order scheme preserving the original pseudo-energy law, we established a conditional finite-time error
estimate with second-order temporal and spectral spatial accuracy, together with local solvability of the scalar correction equation.
Numerical experiments confirm the predicted accuracy and demonstrate robust performance in $\varepsilon$- and $\tau$-dependent multiscale
regimes, pulse splitting, and long-time simulations. These results indicate that the proposed framework provides an efficient and reliable structure-preserving approach for the numerical simulation of multiscale pattern-forming dynamics in the Gierer--Meinhardt system. Future work will focus on extensions to more general parameter regimes, higher-order schemes in time, and adaptive spatial and temporal discretizations.

\bibliography{GM-system-BIB}
\end{document}